\documentclass[pdflatex,sn-mathphys-num]{sn-jnl}

\usepackage{graphicx}%
\usepackage{multirow}%
\usepackage{amsmath,amssymb,amsfonts}%
\usepackage{amsthm}%
\usepackage{mathrsfs}%
\usepackage{xcolor}%
\usepackage{textcomp}%
\usepackage{manyfoot}%
\usepackage{booktabs}%
\usepackage{algorithm}%
\usepackage{algorithmicx}%
\usepackage{algpseudocode}%
\usepackage{listings}%
\usepackage{epstopdf}
\usepackage{psfrag}
\usepackage{rotating}
\usepackage{dsfont}
\usepackage{stmaryrd}
\usepackage{mathtools}
\usepackage{siunitx}
\usepackage{pgfpages}
\usepackage[Euler]{upgreek} 
\usepackage{isomath}
\usepackage{physics}
\usepackage{pifont} 
\usepackage{bbm}
\usepackage{empheq}
\usepackage[thicklines]{cancel}
\usepackage{subcaption}
\usepackage{natbib}

\usepackage{fancyvrb}
\usepackage{ifdraft}
\usepackage{xspace}
\usepackage{array}
\usepackage{multido}
\usepackage{enumerate}
\usepackage[utf8]{inputenc}
\newlength\figureheight 
\newlength\figurewidth 
\usepackage{pgfplots}
\pgfplotsset{compat=newest}
\pgfplotsset{plot coordinates/math parser=false}
\allowdisplaybreaks

\usepackage{scalefnt}

\newtheoremstyle{specialcasestyle}{1mm}{1mm}{\upshape}{}{\bfseries\upshape}{.}{0mm}{}
\theoremstyle{specialcasestyle}

\newcommand*{\Var}[1]{\ensuremath{\mathrm{Var}\left[#1\right]}}
\newcommand*{\E}[1]{\ensuremath{\mathbb{E}\left[#1\right]}}
\newcommand*{\prob}[1]{\ensuremath{\mathbb{P}\left[#1\right]}}
\newcommand*{\tol}{\ensuremath{\mathrm{TOL}}}
\newcommand*{\scalarprod}[2]{\ensuremath{\langle#1\,, #2\rangle}}

\newcommand{\red}[1]{{\color{red}#1}}

\theoremstyle{thmstyleone}%
\newtheorem{theorem}{Theorem}
\newtheorem{proposition}[theorem]{Proposition}%

\theoremstyle{thmstyletwo}%
\newtheorem{example}{Example}%

\theoremstyle{thmstylethree}%
\newtheorem{assump}{Assumption}%

\begin{document}

\title[MLMCISNS4SDE]{Multilevel importance sampling with Brownian-bridge preintegration for SDE rare-event probabilities}


\author*[1]{\fnm{Shyam Mohan} \sur{Subbiah Pillai}}\email{pillai@wias-berlin.de}

\author[2]{\fnm{Nadhir} \sur{Ben Rached}}\email{N.BenRached@leeds.ac.uk}

\author[3]{\fnm{Ra{\'u}l} \sur{Tempone}}\email{raul.tempone@kaust.edu.sa}

\affil*[1]{\orgname{Weierstrass Institute for Applied Analysis and Stochastics}, \orgaddress{\postcode{10117} \city{Berlin}, \country{Germany}}}

\affil[2]{\orgdiv{Department of Statistics, School of Mathematics}, \orgname{University of Leeds}, \orgaddress{\city{Leeds}, \postcode{LS2 9JT}, \country{United Kingdom}}}

\affil[3]{\orgdiv{Computer, Electrical and Mathematical Sciences \& Engineering Division (CEMSE)}, \orgname{King Abdullah University of Science and Technology (KAUST)}, \orgaddress{\city{Thuwal}, \country{Saudi Arabia}}}



\abstract{Multilevel Monte Carlo (MLMC) estimators for rare-event probabilities suffer from high coefficient of variation and slow level-difference variance-decay caused by the discontinuous indicator. This work combines Wiener path-space importance sampling with Brownian-bridge numerical preintegration to address both issues. Importance sampling reduces the coefficient of variation, while preintegration replaces the discontinuous indicator by a smooth conditional expectation and restores the MLMC variance decay of Lipschitz-continuous functionals. Under standard bias, preintegration, and variance-decay assumptions, this work derives the resulting complexity. Numerical experiments on two SDE examples demonstrate substantial variance reduction and recover the variance-decay and complexity rates characteristic of Lipschitz-continuous functionals.}




\maketitle

\section{Introduction}
\label{sec:intro}

This work develops an efficient Monte Carlo (MC) estimator of rare-event probabilities associated with stochastic differential equations (SDEs) driven by Wiener processes. Rare-event probabilities arise in many applications including financial risk estimation~\cite{Agarwal:2018aa}, extreme weather event prediction~\cite{Le-Priol:2024aa}, and aerospace safety~\cite{Morio:2016aa}. Vanilla MC becomes prohibitively expensive because its relative statistical error scales with the coefficient of variation, which grows as the target probability decreases~\cite{Kroese:2013aa}. Importance sampling (IS) addresses this problem by changing the Wiener path measure to minimise the estimator's variance. The seminal works~\cite{Newton:1994aa,Awad:2012aa} linked the optimal IS measure change to the linear Kolmogorov backward partial differential equation (PDE), and subsequent studies have applied this approach for SDEs in various contexts: interacting particle systems~\cite{Ben-Rached:2024aa}, communication systems~\cite{Amar:2025aa}, and Kalman filtering~\cite{Rached:2025aa}. These Euler--Maruyama IS estimators achieve a computational complexity of $\order{\tol_\mathrm{r}^{-3}}$ for a prescribed relative error tolerance $\tol_\mathrm{r}$.  

Multilevel Monte Carlo (MLMC) can reduce the discretisation cost to near-canonical $\order{\tol_\mathrm{r}^{-2} \left( \log \tol_\mathrm{r}^{-1} \right)^2}$ complexity with non-constant diffusion and Lipschitz-continuous observables~\cite{Giles:2008aa}. However, plain MLMC retains the large coefficient of variation of rare-event estimators. Combining IS and MLMC reduces this cost for Lipschitz-continuous rare-event observables, as shown in  various contexts: quantitative finance~\cite{Ben-Alaya:2023aa}, interacting particle systems~\cite{Ben-Rached:2024ab}, and occupation time estimation~\cite{Ben-Amar:2026aa}. For discontinuous indicator observables, however, the MLMC level-difference variances can decay more slowly~\cite{Avikainen:2009aa}. In particular, Euler--Maruyama MLMC for SDE probabilities yields an MLMC complexity of $\order{\tol_\mathrm{r}^{-2.5}}$~\cite{Giles:2009aa}.

There has been considerable research to address this challenge (see~\cite{Giles:2024aa} for a full survey). Conditional expectation smoothing via Brownian-bridge preintegration~\cite{Bayer:2018aa} addresses this loss of regularity by isolating the discontinuity in one Gaussian variable and integrating it out conditionally using one-dimensional quadrature~\cite{Bayer:2023aa}. Applied to MLMC estimators of digital options, this approach recovers optimal complexity rates and bounded estimator kurtosis~\cite{Bayer:2024aa}. This estimator still does not address the large coefficient of variation problem for rare-event probabilities. This work proposes a novel combination of IS and Brownian bridge preintegration to tackle the two main sources of inefficiency: i) high coefficient of variation, and ii) poor MLMC variance decay. The novelty here is their multilevel coupling: IS controls event rarity, while Brownian-bridge preintegration restores the level-difference variance decay lost to the indicator observable. The primary contributions of this work are as follows:

\begin{enumerate}
	\item This work combines Wiener path-space IS with the Brownian-bridge preintegration of~\cite{Bayer:2024aa}, using a numerical approximation of the variance-minimising measure change (see Proposition~\ref{prop:optimal_is}) across all levels.
	\item This work combines Brownian bridge preintegration with the common-likelihood MLMC coupling of~\cite{Ben-Amar:2026aa} and derives the resulting complexity (Theorem~\ref{th:mlmcisns_complexity}) based on explicit assumptions on the Euler--Maruyama bias, level-difference variance decay and level-wise preintegration error (see Assumptions~\ref{ass:euler_bias}-\ref{ass:mlmcisns_variance}).
	\item Numerical experiments demonstrate the improved MLMC  variance-decay and complexity rates in the examples considered (see Examples~\ref{ex:logistic}-\ref{ex:langevin}).
\end{enumerate}

Section~\ref{sec:setting} introduces the problem setting and standard MC/MLMC estimators. Section~\ref{sec:mlmcisns} develops the IS, MLMC likelihood coupling, and Brownian-bridge preintegration and derives the resulting complexity. Section~\ref{sec:numerics} presents numerical experiments that demonstrate the proposed estimator's effectiveness for rare-event probabilities.
%
%

\section{Problem setting}
\label{sec:setting}

This work considers  the following multi-dimensional It\^o SDE for the process $X:[0,T] \cross \Omega \rightarrow \mathbb{R}^d$, defined on the probability space $(\Omega, \mathcal{F},\{\mathcal{F}_t\}_{t \geq 0},\mathbb{P})$, where $\mathcal{F}_t$ represents the filtration of a standard Wiener process $\{W(t):t \in [0,T]\}$.
\begin{empheq}[left=\empheqlbrace, right = ,]{equation} 
    \label{eqn:sde}
    \begin{alignedat}{2}
        \dd X(t) &= b\left(t,X(t)\right) \dd t + \sigma \left(t,X(t)\right) \dd W(t), \quad t>0, \\
        X(0) &= x_0, 
    \end{alignedat}
\end{empheq}
where $W:[0,T] \times \Omega \rightarrow \mathbb{R}^{d'}$ represents a standard $d'$-dimensional Wiener process with mutually independent components, and $x_0 \in \mathbb{R}^d$ indicates the initial state. The measurable functions $b : [0,T] \cross \mathbb{R}^d \rightarrow \mathbb{R}^d$ and $\sigma:[0,T] \cross \mathbb{R}^d \rightarrow \mathbb{R}^{d \cross d'}$ represent the drift and diffusion functions/coefficients respectively.

\textbf{Standing assumptions:} Throughout, $b$ and $\sigma$ are globally Lipschitz, satisfy a linear growth condition, and have bounded derivatives up to order four. Furthermore, the diffusion matrix $\sigma \sigma^\mathrm{tr}$ is uniformly elliptic. These assumptions ensure existence and uniqueness of solutions to~\eqref{eqn:sde}~\cite{Oksendal:2013aa} and its corresponding Kolmogorov backward equation (KBE)~\cite{Shreve:1991aa}, and weak convergence of~\eqref{eqn:sde} to its Euler--Maruyama approximation~\cite{Kloeden:1992aa}.

\subsection{Monte Carlo estimation of rare-event probabilities}
\label{sec:rare}

Let $T>0$ be a finite terminal time, $h:\mathbb{R}^d \rightarrow \mathbb{R}$ be a measurable scalar observable, and $K \in \mathbb{R}$ be a threshold parameter determining the event probability. This work considers the MC estimation of $\prob{h(X(T)) > K}$, based on simulating approximate paths of the SDE~\eqref{eqn:sde}. This work employs the Euler--Maruyama time discretisation scheme to produce approximate sample paths of  $X$~\cite{Kloeden:1992aa}. Consider a discretisation $0=t_0 < t_1 < t_2 < \ldots < t_N$ of the domain $[0,T]$ with $N \in \mathbb{N}$ time steps. Let $\bar{X}_N$ denote the time-discretised version of $X$. Then, the Euler--Maruyama scheme for~\eqref{eqn:sde} is given as follows:
\begin{empheq}[left=\empheqlbrace, right = ,]{equation} 
    \label{eqn:sde_euler}
    \begin{alignedat}{2}
        \bar{X}_N(t_{n+1}) &= \bar{X}_N(t_{n}) + b\left(t_n,\bar{X}_N(t_n)\right) \Delta t_n \\
        &\qquad + \sigma \left(t_n,\bar{X}_N(t_n)\right) \Delta W(t_n), \quad n=0,\ldots,N-1 \\
        \bar{X}_N(t_0) &= X(0) = x_0, 
    \end{alignedat}
\end{empheq}
where $\Delta t_n := t_{n+1} - t_n$ and each component of $\Delta W(t_n)$ is sampled from $\mathcal{N}(0, \Delta t_n)$. Given $M$ independent samples of $\bar{X}_N(t_N)$, the MC approximation of $\prob{h(X(T)) > K}$ is the following sample average:
\begin{align}
\label{eqn:mc_estimator}
	&\prob{h(X(T)) > K} \approx \mathcal{A}_\mathrm{MC}:= \frac{1}{M} \sum_{m=1}^M \mathbbm{1}_{\{h(\bar{X}_N(t_N)) > K\}} \left( \omega^{(m)} \right), \\ 
	&\Rightarrow \E{\mathcal{A}_\mathrm{MC}} = p_N, \quad \Var{\mathcal{A}_\mathrm{MC}} = \frac{p_N \left(1 - p_N \right)}{M}, \nonumber
\end{align}
where $p_N := \prob{h(\bar{X}_N(T)) > K}$, $\mathbbm{1}_{\{\cdot\}}$ denotes the indicator observable and $\omega^{(m)}$ denotes the $m$th realisation of $\omega$, the set of random variables employed to generate a realisation of $\bar{X}_N(t_N)$ using~\eqref{eqn:sde_euler}. The objective is to build a MC estimator $\mathcal{A}_\mathrm{MC}$ of $\prob{h(X(T)) > K}$ that satisfies a relative error tolerance $\tol_\mathrm{r} > 0$ for a given confidence level determined by $0 < \nu \ll 1$ in the following sense:
\begin{equation}
\label{eqn:mc_tol}
	\prob{\frac{\abs{\mathcal{A}_\mathrm{MC} - \prob{h(X(T)) > K}}}{\prob{h(X(T)) > K}} \geq \tol_\mathrm{r}} \leq \nu,
\end{equation}
with minimal computational effort. This work aims to compute rare-event probabilities associated with the final state $X(T)$, implying that the set $\{h(X(T)) > K\}$ lies deep in the tail of the law of $X(T)$. The estimator's coefficient of variation is:
\begin{equation}
\label{eqn:mc_cov}
	\mathrm{CV}\left[ \mathcal{A}_\mathrm{MC} \right] := \frac{\sqrt{\Var{\mathcal{A}_\mathrm{MC}}}}{\E{\mathcal{A}_\mathrm{MC}}} = \sqrt{\frac{1-p_N}{M p_N}}
\end{equation}
Using the Central Limit Theorem~\cite{Lefebvre:2007aa}, controlling the relative statistical error requires $M \propto \left( \tol_\mathrm{r}^{-2} \right) \frac{1-p_N}{p_N}$. Thus, for rare events, the sample size grows like $\order{p_N^{-1}}$, making vanilla MC infeasible~\cite{Kroese:2013aa}. Moreover, the computational complexity of the MC estimator~\eqref{eqn:mc_estimator} to satisfy a relative error tolerance in the sense of~\eqref{eqn:mc_tol} is $\order{\tol_\mathrm{r}^{-3}}$, given standard Euler--Maruyama weak convergence of order one~\cite{Talay:1990aa}. 

\subsection{Multilevel Monte Carlo}
\label{sec:mlmc}

The MC estimator~\eqref{eqn:mc_estimator} samples all trajectories at a fixed high resolution $N$ to satisfy~\eqref{eqn:mc_tol} for given $\tol_\mathrm{r}$. MLMC is based on generalised control variates and performs most trajectory simulations at cheaper, coarse resolutions, with relatively few simulations at the costlier, fine resolutions, thus reducing the estimator's complexity rate~\cite{Giles:2008aa}. For this, a geometric sequence of resolutions/levels is defined for $\ell = 0,1,\ldots,L$ as $N_\ell = N_0 \times 2^\ell$. Let $G := \mathbbm{1}_{\{h(X(T)) > K\}}$, $G_\ell:=\mathbbm{1}_{\{h(\bar{X}_{N_\ell}(T)) > K\}}$, and $G_{-1} = 0$. For a given finest level $L \in \mathbb{N}$, MLMC uses:
\begin{equation}
\label{eqn:mlmc_telescoping}
	\E{G_L} = \sum_{\ell=0}^L \E{G_\ell - G_{\ell-1}},
\end{equation}
and estimates each term in~\eqref{eqn:mlmc_telescoping} independently:
\begin{equation}
\label{eqn:mlmc_est}
	\mathcal{A}_\mathrm{MLMC} = \sum_{\ell=0}^L \frac{1}{M_\ell} \sum_{m=1}^{M_\ell} \left( G_\ell - G_{\ell-1} \right) \left( \omega^{(\ell,m)} \right) \cdot
\end{equation}
Within each level, $G_\ell$ and $G_{\ell-1}$ are correlated by using the same underlying Wiener process. Instead of satisfying a prescribed relative error tolerance $\tol_\mathrm{r}$ in the sense of~\eqref{eqn:mc_tol}, the accuracy is split between the relative bias and statistical errors using a fixed parameter $\theta \in (0,1)$ and imposing the following stricter constraints for a confidence level determined by $0 < \nu \ll 1$:
\begin{align}
	\label{eqn:mlmc_bias_constraint}
	&\text{Relative bias:} \quad \frac{\abs{\E{G} - \E{G_L}}}{\E{G}} \leq (1-\theta) \tol_\mathrm{r}, \\
	\label{eqn:mlmc_stat_constraint}
	&\text{Relative statistical error:} \quad \prob{\frac{\abs{\E{G_L} - \mathcal{A}_\mathrm{MLMC}}}{\E{G}} \geq \theta \tol_\mathrm{r}} \leq \nu.
\end{align}
The finest level $L$ controls the relative bias, while the sample numbers $\{M_\ell\}_{\ell=0}^L$ control the relative statistical error. 

\begin{proposition}{(Optimal MLMC complexity~\cite{Giles:2015aa})}
\label{prop:mlmc_complexity}
	Let $\theta \in (0,1)$ and $\nu \in (0,1)$ in~\eqref{eqn:mlmc_bias_constraint} and~\eqref{eqn:mlmc_stat_constraint} be fixed. Under standard well-posedness assumptions for~\eqref{eqn:sde}, if there exist positive constants $\alpha, \beta, \gamma, c_1, c_2, c_3$ such that $\alpha \geq \frac{1}{2} \min(\beta,\gamma)$ and
	\begin{enumerate}
		\item $\abs{\E{G_\ell - G}} \leq c_1 2^{-\alpha \ell}$,
		\item $\Var{G_\ell - G_{\ell-1}} \leq c_2 2^{-\beta \ell}$,
		\item $\mathcal{W}[G_\ell - G_{\ell-1}] \leq c_3 2^{\gamma \ell}$,
	\end{enumerate}
	where $\mathcal{W}[A]$ denotes the computational cost to sample the random variable $A$, then there exists a constant $c_4 > 0$ such that for any $\tol_\mathrm{r} < \exp{-1}$ there are values $L$ and $\{M_\ell\}_{\ell=0}^L$ for which $\mathcal{A}_\mathrm{MLMC}$ satisfies a relative error tolerance $\tol_\mathrm{r}$ in the sense of~\eqref{eqn:mlmc_bias_constraint} and~\eqref{eqn:mlmc_stat_constraint} (and hence in the sense of~\eqref{eqn:mc_tol}) with a computational complexity satisfying
	\begin{equation}
	\label{eqn:mlmc_complexity}
		\mathcal{W}[\mathcal{A}_\mathrm{MLMC}] \leq c_4 \tol_\mathrm{r}^{-2-\max \left( 0, \frac{\gamma - \beta}{\alpha} \right)} \left( \log \tol_\mathrm{r}^{-1} \right)^{2 \times \mathbbm{1}_{\{\beta=\gamma\}}} \cdot
	\end{equation}
\end{proposition}
For Euler--Maruyama and discontinuous indicator observable, one typically obtains $\alpha = 1$, $\beta=0.5$ and $\gamma=1$ under density regularity assumptions (see~\cite{Bally:1995ab, Avikainen:2009aa, Giles:2009aa} for the analysis), yielding $\order{\tol_\mathrm{r}^{-2.5}}$ complexity. For Lipschitz-continuous observables, $\beta = 1$~\citep{Kloeden:1992aa}, yielding $\order{\tol_\mathrm{r}^{-2} \left( \log \tol_\mathrm{r} \right)^2}$ complexity. If the diffusion is constant, $\beta=1$ for the indicator and $\beta = 2$ for Lipschitz-continuous observables, yielding $\order{\tol_\mathrm{r}^{-2} \left( \log \tol_\mathrm{r} \right)^2}$ and $\order{\tol_\mathrm{r}^{-2}}$ complexity respectively.

\section{Designing an efficient MLMC estimator}
\label{sec:mlmcisns}

Two mechanisms are needed for an efficient rare-event MLMC estimator. IS controls the coefficient of variation, while MLMC reduces the estimator's complexity exponent. IS alone leaves the computational complexity at $\order{\tol_\mathrm{r}^{-3}}$, and MLMC alone inherits the large coefficient of variation of rare-event estimators. This section combines IS, MLMC, and later Brownian-bridge preintegration.

\subsection{Importance sampling}
\label{sec:is}

IS changes the probability measure in the Wiener path-space so that rare-event SDE trajectories are observed more frequently and corrected by a likelihood ratio~\cite{Kroese:2013aa}. This is naturally done by the Girsanov transformation~\cite{Oksendal:2013aa}. The variance-minimising change of measure is the Doob $h$-transform associated with the rare-event probability, or equivalently with the solution of a Kolmogorov backward PDE~\cite{Newton:1994aa,Awad:2012aa}.
\begin{proposition}{(Optimal IS for SDEs~\cite{Newton:1994aa})}
\label{prop:optimal_is}
	Let $X$ solve~\eqref{eqn:sde}. Define the measure $\mathbb{P}_t := \mathbb{P} \mid_{\mathcal{F}_t}$. Let $W^\mathbb{Q}$ be a $d'$-dimensional Wiener process in the probability space $(\Omega, \mathcal{F}, \mathbb{Q})$ given by
	\begin{equation}
		\label{eqn:measure_change}
		\dd W^\mathbb{Q}(t) = \dd W(t) - \zeta(t,X(t)) \dd t,
	\end{equation}	  
	where $\zeta:[0,T] \times \mathbb{R}^d \rightarrow \mathbb{R}^{d'}$ is an $\mathcal{F}$-adapted, progressively measurable  Markov process satisfying  Novikov's condition:
	\begin{equation}
		\label{eqn:novikov}
		\mathbb{E}_\mathbb{P}\left[\exp \left\{ \frac{1}{2} \int_0^t \norm{\zeta(s,X(s))}^2 \dd s\right\}\right] < \infty,
	\end{equation}
	and $\mathbb{Q}$ is another probability measure on $(\Omega,\mathcal{F})$ with $\mathbb{Q}_t := \mathbb{Q} \mid_{\mathcal{F}_t}$ and defined by the following Radon--Nikodym derivative:
	\begin{equation}
		\label{eqn:radon_nikodym}
		\frac{\dd \mathbb{P}_t}{\dd \mathbb{Q}_t} = \exp \left\{ -\int_0^t \scalarprod{\zeta(s,X(s))}{\dd W^\mathbb{Q}(s)} - \frac{1}{2} \int_0^t \norm{\zeta(s,X(s))}^2 \dd s \right\} \cdot
	\end{equation}		
	Let the process $X^\zeta:[0,T] \cross \Omega \rightarrow \mathbb{R}^d$ solve the following It\^o SDE:
	\begin{empheq}[left=\empheqlbrace, right = ,]{equation} 
	    \label{eqn:controlled_sde}
	    \begin{alignedat}{2}
	        \dd X^\zeta(t) &= \left( b\left(t,X^\zeta(t)\right) + \sigma\left(t,X^\zeta(t)\right) \zeta \left(t,X^\zeta(t) \right) \right) \dd t \\
	        &\qquad + \sigma \left(t,X^\zeta(t)\right) \dd W^\mathbb{Q}(t), \quad t>0 \\
	        X^\zeta(0) &= X(0) = x_0. 
	    \end{alignedat}
	\end{empheq}
	Then,
	\begin{equation}
		\label{eqn:is_unbiased}
		\prob{h(X(T)) > K} = \mathbb{E}_\mathbb{P}\left[\mathbbm{1}_{\{h(X(T))>K\}}\right] = \mathbb{E}_\mathbb{Q}\left[\mathbbm{1}_{\{h(X^\zeta(T))>K\}} \frac{\dd \mathbb{P}_T}{\dd \mathbb{Q}_T} \right]
	\end{equation}
	Moreover, for the particular choice of the Markov function $\zeta^*$:
	\begin{equation}
		\label{eqn:optimal_control}
		\zeta^*(t,x) = \sigma\left(t,x\right)^\mathrm{tr} \nabla \log u(t,x), \quad \forall (t,x) \in [0,T) \times \mathbb{R}^d,
	\end{equation}
	where $u:[0,T] \times \mathbb{R}^d \rightarrow \mathbb{R}^+$ is the solution to the following linear Kolmogorov backward PDE:
	\begin{empheq}[left=\empheqlbrace, right = \cdot]{equation} 
	    \label{eqn:kbe_control}
	    \begin{alignedat}{2}
	        &\frac{\partial u}{\partial t}(t,x) + \scalarprod{b(t,x)}{\nabla u(t,x)} \\
	        &\qquad + \frac{1}{2} \nabla^2u(t,x) : \left( \sigma(t,x) \sigma(t,x)^\mathrm{tr} \right) = 0, \quad (t,x) \in [0,T) \times \mathbb{R}^d \\
	        &u(T,x) = \mathbbm{1}_{\{h(x)>K\}}, \quad x \in \mathbb{R}^d,
	    \end{alignedat}
	\end{empheq}
	a zero-variance estimator is formally achieved:
	\begin{equation}
		\label{eqn:zero_variance}
		\mathrm{Var}_\mathbb{Q}\left[\mathbbm{1}_{\{h(X^{\zeta^*}(T))>K\}} \frac{\dd \mathbb{P}_T}{\dd \mathbb{Q}_T} \right] = 0 \cdot
	\end{equation}
\end{proposition}
Since the terminal condition in~\eqref{eqn:kbe_control} is discontinuous and $u$ may vanish at $t=T$, the quantity $\nabla \log u$ can become singular near the terminal boundary. Hence, the zero-variance construction in Proposition~\ref{prop:optimal_is} is formal and requires sufficient regularity, and admissibility of $\zeta^*$. In practice, however, $u$, $\nabla u$, and the SDE~\eqref{eqn:controlled_sde} are approximated numerically, so the estimator no longer has zero-variance. Nonetheless, it remains unbiased for the discretised dynamics~\eqref{eqn:controlled_sde} and likelihood~\eqref{eqn:radon_nikodym}. Several works~\cite{Awad:2012aa,Hinds:2022aa,Ben-Rached:2024aa,Ben-Amar:2026aa} have applied this IS scheme for Markov processes and SDEs. Using Euler--Maruyama, the IS estimator of $\prob{h(X(T)) > K}$ is constructed as the following sample average:
\begin{equation}
\label{eqn:is_est}
	\prob{h(X(T)) > K} \approx \mathcal{A}_\mathrm{IS} := \frac{1}{M} \sum_{m=1}^M \mathbbm{1}_{\{h(\bar{X}^\zeta_N(t_N)) > K\}} \mathbb{L}^N \left( \omega^{(m)} \right),
\end{equation}
where $\bar{X}^\zeta_N$ denotes the Euler--Maruyama approximation of $X^\zeta$~\eqref{eqn:controlled_sde} with $N$ time steps and $\mathbb{L}^N$ denotes the time-discretised approximation of~\eqref{eqn:radon_nikodym} defined as follows:
\begin{equation}
\label{eqn:discrete_llhood}
	\mathbb{L}^N = \prod_{n=0}^{N-1} \exp \left\{ - \scalarprod{\Delta W(t_n)}{\zeta(t_n,\bar{X}^\zeta_N(t_n))} - \frac{1}{2} \Delta t_n \norm{\zeta(t_n,\bar{X}^\zeta_N(t_n))}^2 \right\}.
\end{equation}
$\omega^{(m)}$ denotes the $m$th realisation of $\omega$, the set of random variables employed to generate a realisation of $\bar{X}^\zeta_N(t_N)$, and $\Delta W(t_n)$ represents the Wiener increments driving the dynamics of the time-discretised SDE~\eqref{eqn:controlled_sde}. Since $W^\mathbb{Q}$ is a Wiener process in the same measurable space $(\Omega,\mathcal{F})$, the superscript $\mathbb{Q}$ is omitted in the Wiener increments henceforth.  Although IS reduces the coefficient of variation, its complexity still remains $\order{\tol_\mathrm{r}^{-3}}$. Therefore, the next step is to couple this measure change with MLMC. 




\subsection{Coupling adjacent levels under importance sampling}
\label{sec:mlmcis}

Let $G_\ell^\zeta := \mathbbm{1}_{\{h(\bar{X}_{N_\ell}^\zeta(T)) > K\}}$ and $\mathbb{L}^{N_\ell}$ denote the discrete likelihood in~\eqref{eqn:discrete_llhood}, evaluated along the level $\ell$ discretised trajectory of~\eqref{eqn:controlled_sde}. The separate-likelihood coupling approach of~\cite{Ben-Amar:2026aa} is simply the following estimator:  
\begin{equation}
\label{eqn:mlmcis_est_separate}
	\mathcal{A}^\mathrm{sep}_\mathrm{MLMCIS} = \sum_{\ell=0}^L \frac{1}{M_\ell} \sum_{m=1}^{M_\ell} \left( G_\ell^\zeta \mathbb{L}^{N_\ell} - G_{\ell-1}^\zeta \mathbb{L}^{N_{\ell-1}} \right) \left( \omega^{(\ell,m)} \right), \quad G_{-1}^\zeta = 0 \cdot
\end{equation}
$G_\ell^\zeta \mathbb{L}^{N_\ell}$  and $G_{\ell-1}^\zeta \mathbb{L}^{N_{\ell-1}}$ are correlated by summing the Wiener increments for the fine path timesteps to obtain the Wiener increments for the coarse path. The common-likelihood coupling approach of~\cite{Ben-Amar:2026aa} yields the following MLMC estimator:
\begin{equation}
\label{eqn:mlmcis_est}
	\mathcal{A}_\mathrm{MLMCIS} = \sum_{\ell=0}^L \frac{1}{M_\ell} \sum_{m=1}^{M_\ell} \left( G_\ell^\zeta - \tilde{G}_{\ell-1}^\zeta \right) \mathbb{L}^{N_\ell} \left( \omega^{(\ell,m)} \right), \quad \tilde{G}_{-1}^\zeta = 0 \cdot
\end{equation}
$G_\ell^\zeta$ and $\mathbb{L}^{N_\ell}$ are obtained using Euler--Maruyama discretisation of~\eqref{eqn:controlled_sde} and~\eqref{eqn:discrete_llhood} respectively. Let $\tilde{G}_{\ell-1}^\zeta := \mathbbm{1}_{\{h(\tilde{X}_{N_{\ell-1}}^\zeta(T)) > K\}}$. The coarse path $\tilde{X}_{N_{\ell-1}}^\zeta$ is generated from the fine-level shifted increments and an effective control $\tilde{\zeta}$. That is,
\begin{align}
\label{eqn:common_llhood_wiener_coupling}
	\Delta \tilde{W}(t_{n,\ell-1}) &= \Delta \tilde{W}(t_{2n,\ell}) + \Delta \tilde{W}(t_{2n+1,\ell}), \quad n = 0,1,\ldots,N_{\ell-1}-1, \\
	\Delta \tilde{W}(t_{k,\ell}) &= \Delta W(t_{k,\ell}) + \zeta(t_{k,\ell}, \bar{X}^\zeta_{N_\ell}(t_{k,\ell})) \Delta t_{\ell}, \quad k=0,1,\ldots,N_{\ell}-1 \cdot \nonumber
\end{align} 
This yields the following discrete dynamics for $\tilde{X}_{N_{\ell-1}}^\zeta$:
\begin{empheq}[left=\empheqlbrace, right = ,]{equation} 
    \label{eqn:mlmcis_euler_coarse}
    \begin{alignedat}{2}
        &\tilde{X}^\zeta_{N_{\ell-1}}(t_{n+1,\ell-1}) = \tilde{X}^\zeta_{N_{\ell-1}}(t_{n,\ell-1}) + b\left(t_{n,\ell-1},\tilde{X}^\zeta_{N_{\ell-1}}(t_{n,\ell-1})\right) \Delta t_{\ell-1} \\
        &\quad + \sigma \left(t_{n,\ell-1},\tilde{X}^\zeta_{N_{\ell-1}}(t_{n,\ell-1})\right) \left( \Delta W(t_{n,\ell-1}) + \tilde{\zeta}_{n,\ell-1} \Delta t_{\ell-1} \right),\\
        &\tilde{X}^\zeta_{N_{\ell-1}}(t_{0,\ell-1}) = X(0) = x_0, \quad t_{n,\ell-1} = n \Delta t_{\ell-1}, \quad n=0,\ldots,N_{\ell-1}-1 \nonumber
    \end{alignedat}
\end{empheq}
where, for all $n=0,\ldots,N_{\ell-1}-1$,
\begin{align}
	\Delta W(t_{n,\ell-1}) &= \Delta W(t_{2n,\ell}) + \Delta W(t_{2n+1,\ell}), \nonumber \\
	\label{eqn:mlmcis_coarse_coupling}
	\tilde{\zeta}_{n,\ell-1} &= \frac{1}{2} \left[ \zeta(t_{2n,\ell},\bar{X}^\zeta_{N_\ell}(t_{2n,\ell})) + \zeta(t_{2n+1,\ell},\bar{X}^\zeta_{N_\ell}(t_{2n+1,\ell})) \right] \cdot
\end{align}
$\zeta$ is assumed to be sufficiently regular for the Euler--Maruyama paths of~\eqref{eqn:controlled_sde} to satisfy the standard SDE strong convergence bounds in~\cite{Kloeden:1992aa}. Under uniform fourth-moment bounds on $\mathbb{L}^{N_\ell}$, the variance of the level difference estimator with common-likelihood coupling is:
\begin{equation*}
	\Var{ \left( G_\ell^\zeta - \tilde{G}_{\ell-1}^\zeta \right) \mathbb{L}^{N_\ell}} \leq \E{\abs{G_\ell^\zeta - \tilde{G}_{\ell-1}^\zeta}^{4}}^\frac{1}{2} \E{\abs{\mathbb{L}^{N_\ell}}^{4}}^\frac{1}{2} \cdot 
\end{equation*}
On the other hand, the level-difference variance of $\mathcal{A}^\mathrm{sep}_\mathrm{MLMCIS}$ also contains the term $\E{\abs{\mathbb{L}^{N_\ell} - \mathbb{L}^{N_{\ell-1}}}^2}$. Thus, the separate-likelihood approach requires $\mathbb{L}^2$-convergence of the coupled likelihood, making the common-likelihood coupling preferable for preserving fine-coarse path correlation. Nevertheless, for the indicator observable, the term $\E{\abs{G_\ell^\zeta - \tilde{G}_{\ell-1}^\zeta}^{4}}$ decays at a limited rate due to the discontinuity, motivating the smoothing step in Section~\ref{sec:ns}.
%
%
%

\subsection{Smoothing via Brownian-bridge preintegration}
\label{sec:ns}

Let $W = \{W(t)\}_{t \in [0,T]}$ be the $d'$-dimensional Wiener process driving the SDE~\eqref{eqn:controlled_sde}. The Brownian bridge construction of $W$ is represented as:
\begin{equation}
	\label{eqn:brownian_bridge_form}
	W(t) = \frac{t}{T} W(T) + B(t) = \frac{t}{\sqrt{T}} Z_1 + B(t), \quad t \in [0,T],
\end{equation}
where
\begin{equation}
\label{eqn:terminal_bridge_value}
	Z_1 := \frac{W(T)}{\sqrt{T}} \sim \mathcal{N}(0,\mathbb{I}_{d'}),
\end{equation}
and $B(t)$ is the $d'$-dimensional Brownian bridge, independent of $Z_1$. Let $\mathbf{Z} \sim \mathcal{N}(0,\mathbb{I}_{d' \times N})$ denote the set of independent standard normal variables used to generate a uniform Euler--Maruyama time-discretisation of~\eqref{eqn:controlled_sde} with $N$ time steps. The set $\mathbf{Z}$ is decomposed into:
\begin{equation*}
	\mathbf{Z} = (Y, \mathbf{Z}_{-1}), \quad Y \sim \mathcal{N}(0,1), \quad \mathbf{Z}_{-1} \sim \mathcal{N}(0,\mathbb{I}_{d' \times N - 1}),
\end{equation*}
where $Y$ is independent of $\mathbf{Z}_{-1}$, and $\mathbf{Z}_{-1}$ indicates the vector $\mathbf{Z}$ without its first component. In this work, $Y$ is the standard normal variable generating the first component of $W(T)$. The mapping from $\mathbf{Z}$ to the Euler--Maruyama approximation of $\bar{X}_N^\zeta(T)$ is defined as:
\begin{equation*}
	\chi_N: \mathbb{R}^{d' \times N} \rightarrow \mathbb{R}^{d}, \quad \bar{X}_N^\zeta(T) = \chi_N(\mathbf{Z}),
\end{equation*}
For the IS estimator~\eqref{eqn:is_est}, define
\begin{equation*}
	g_N(Y,\mathbf{Z}_{-1}) := \mathbbm{1}_{\{h(\chi_N(Y,\mathbf{Z}_{-1}))>K\}} \mathbb{L}^N(Y,\mathbf{Z}_{-1}) \cdot
\end{equation*}
Hence,
\begin{equation*}
	\prob{h(X(T))>K} \approx \E{\mathbbm{1}_{\{h(\bar{X}_N^\zeta(T))>K\}} \mathbb{L}^N} = \E{g_N(\mathbf{Z})} = \E{I_N(\mathbf{Z}_{-1})},
\end{equation*}
where
\begin{equation}
\label{eqn:smoothed_integrand}
	I_N(\mathbf{z}_{-1}) = \int_\mathbb{R} g_N(y,\mathbf{z}_{-1}) \rho(y) \dd y,
\end{equation}
and $\rho$ denotes the standard normal density function. For fixed $\mathbf{z}_{-1}$, assume there exists a $\lambda \in \{-1,1\}$ such that the mapping $y \mapsto h(\chi_N(y,\mathbf{z}_{-1}))$ satisfies the monotonicity condition $\lambda \partial_y h(\chi_N(y,\mathbf{z}_{-1})) > 0$ for all $y \in \mathbb{R}$, and the infinite growth condition $\lim_{y \rightarrow \pm \infty} \lambda \left( h(\chi_N(y,\mathbf{z}_{-1})) - K \right) = \pm \infty$. Then, the following equation
\begin{equation}
	\label{eqn:root_finding}
	h(\chi_N(y,\mathbf{z}_{-1})) - K = 0
\end{equation}
has a unique root $y_N^*(\mathbf{z}_{-1}) \in \mathbb{R}$. The integral~\eqref{eqn:smoothed_integrand} is split into regions either side of this root. 
\begin{equation}
\label{eqn:smoothed_integrand_split}
	I_{N}(\mathbf{z}_{-1}) = \int_{-\infty}^{y_N^*(\mathbf{z}_{-1})} g_N(y,\mathbf{z}_{-1}) \rho(y) \dd y + \int_{y_N^*(\mathbf{z}_{-1})}^{\infty} g_N(y,\mathbf{z}_{-1}) \rho(y) \dd y \cdot
\end{equation} 
Since $g_N$ contains the indicator function, one of the integrals in~\eqref{eqn:smoothed_integrand_split} will vanish, depending on whether the mapping $y \mapsto h(\chi_N(y,\mathbf{z}_{-1}))$ is increasing/decreasing. Numerically, the scalar root-finding problem~\eqref{eqn:root_finding} is solved using Newton iteration, yielding an approximation $\bar{y}_N^*$ of $y_N^*$. This approach can be extended to the case of finitely many roots as discussed in~\cite{Bayer:2023aa}. The remaining integral is then  evaluated numerically using a one-sided Gauss--Laguerre quadrature rule with $M_\mathrm{Lag}$ nodes to obtain:
\begin{equation}
\bar{I}_N(\mathbf z_{-1}) = \sum_{k=1}^{M_{\mathrm{Lag}}} w_k \mathbb{L}^N \bigl( \bar{y}_N^* + \lambda \xi_k, \mathbf z_{-1} \bigr) \rho(\bar{y}_N^* + \lambda \xi_k) \exp{\xi_k},
\label{eqn:laguerre}
\end{equation}
where ${(\xi_k,w_k)}_{k=1}^{M_{\mathrm{Lag}}}$ denote the corresponding Laguerre nodes and weights, and $\lambda = \pm 1$ for an increasing/decreasing mapping $y \mapsto h(\chi_N(y,\mathbf{z}_{-1}))$ respectively. The original discontinuous indicator observable is therefore replaced by the smoother conditional expectation $\bar{I}_N(\mathbf Z_{-1})$, which is  directly incorporated into $\mathcal{A}_\mathrm{MLMCIS}$ to obtain the final estimator.



\subsection{Final estimator}
\label{sec:estimator}

At level $\ell$, one realisation of $(Y,\mathbf{Z}_{-1}) \in \mathbb{R}^{d' \times N_\ell}$ is employed to generate the fine path $\bar{X}_{N_\ell}^\zeta(T)$, the coarse path $\tilde{X}_{N_{\ell-1}}^\zeta(T)$ using the common-likelihood approach, and the fine-path likelihood $\mathbb{L}^{N_\ell}$. Hence, $(Y,\mathbf{Z}_{-1}) \mapsto \left\{ \bar{X}_{N_\ell}^\zeta(T), \tilde{X}_{N_{\ell-1}}^\zeta(T), \mathbb{L}^{N_\ell} \right\} (Y,\mathbf{Z}_{-1})$. For fixed $\mathbf{Z}_{-1}$, the fine-path root $y_\ell^*$ and coarse-path root with common-likelihood coupling~\eqref{eqn:mlmcis_coarse_coupling} $y_{\ell-1}^*$ are defined respectively by:
\begin{equation}
\label{eqn:mlmcisns_root_eqns}
	h(\chi_{N_\ell}(y_\ell^*,\mathbf{Z}_{-1})) - K = 0, \qquad h(\tilde{X}_{N_{\ell-1}}^\zeta(T)(y_{\ell-1}^*,\mathbf{Z}_{-1})) - K = 0 \cdot
\end{equation}
Define
\begin{align*}
	I_\ell(\mathbf{z}_{-1}) &= \int_\mathbb{R} \mathbbm{1}_{\{h(\bar{X}_{N_{\ell}}^\zeta(T)(y,\mathbf{z}_{-1}))>K\}} \mathbb{L}^{N_\ell}(y,\mathbf{z}_{-1}) \rho(y) \dd y, \\
	\mathcal{I}_{\ell-1}(\mathbf{z}_{-1}) &= \int_\mathbb{R} \mathbbm{1}_{\{h(\tilde{X}_{N_{\ell-1}}^\zeta(T)(y,\mathbf{z}_{-1}))>K\}} \mathbb{L}^{N_\ell}(y,\mathbf{z}_{-1}) \rho(y) \dd y, \qquad \mathcal{I}_{-1} = 0 \cdot
\end{align*}
Replacing $I_\ell$ and $\mathcal{I}_{\ell-1}$ by their Gauss--Laguerre approximations, one obtains the following MLMC estimator.
\begin{equation}
\label{eqn:mlmcisns_est}
	\mathcal{A}_\mathrm{MLMCISNS} = \sum_{\ell=0}^L \frac{1}{M_\ell} \sum_{m=1}^{M_\ell} \left( \bar{I}_\ell - \bar{\mathcal{I}}_{\ell-1} \right) \left( \omega^{(\ell,m)} \right), \quad \bar{\mathcal{I}}_{-1} = 0 \cdot
\end{equation}
$\omega^{(\ell,m)}$ denotes the $m$th realisation of the set of random variables $\mathbf{Z}_{-1}$ generated at level $\ell$. In~\eqref{eqn:mlmcisns_est},  
\begin{align}
	\bar{I}_{\ell}\left( \omega^{(\ell,m)} \right) &= \sum_{k=1}^{M_{\mathrm{Lag}}} w_k \mathbb{L}^{N_\ell} \bigl( \bar{y}_\ell^* + \lambda \xi_k, \mathbf Z_{-1} \bigr) \rho(\bar{y}_\ell^* + \lambda \xi_k) \exp{\xi_k}, \nonumber \\
	\label{eqn:preconditioned_common_llhood_variable}
	\bar{\mathcal{I}}_{\ell-1}\left( \omega^{(\ell,m)} \right) &= \sum_{k=1}^{M_{\mathrm{Lag}}} w_k \mathbb{L}^{N_\ell} \bigl( \tilde{y}_{\ell-1}^* + \lambda \xi_k, \mathbf Z_{-1} \bigr) \rho(\tilde{y}_{\ell-1}^* + \lambda \xi_k) \exp{\xi_k},
\end{align}
where $\bar{y}_\ell^*$ and $\tilde{y}_{\ell-1}^*$ are numerical approximations of the roots $y_\ell^*$ and $y_{\ell-1}^*$ defined in~\eqref{eqn:mlmcisns_root_eqns}. By construction,
\begin{equation}
\label{eqn:mlmcisns_telescoping_identity}
	\E{\mathcal{A}_\mathrm{MLMCISNS}} = \E{I_L(\mathbf{Z}_{-1})} + \sum_{\ell=0}^{L} \left( \E{\left(\bar{I}_{\ell} - \bar{\mathcal{I}}_{\ell-1} \right)(\mathbf{Z}_{-1})} - \E{\left(I_{\ell} - I_{\ell-1}\right)(\mathbf{Z}_{-1})} \right) \cdot
\end{equation}
The relative error of $\mathcal{A}_\mathrm{MLMCISNS}$ is bounded as follows:
\begin{align}
\label{eqn:mlmcisns_error_decomp}
	&\frac{\abs{\mathcal{A}_\mathrm{MLMCISNS} - \prob{h(X(T)) > K}}}{\prob{h(X(T)) > K}} \leq \underbrace{\frac{\abs{\prob{h(X(T)) > K} - \prob{h(\bar{X}_{N_L}(T)) > K}}}{\prob{h(X(T)) > K}}}_{=\epsilon_b, \text{ Relative bias}} \\
	&\qquad + \underbrace{\frac{\abs{\E{I_{L}(\mathbf{Z}_{-1})} - \E{\mathcal{A}_\mathrm{MLMCISNS}}}}{\prob{h(X(T)) > K}}}_{=\epsilon_r, \text{ Relative root-finding and quadrature error}} + \underbrace{\frac{\abs{\E{\mathcal{A}_\mathrm{MLMCISNS}} - \mathcal{A}_\mathrm{MLMCISNS}}}{\prob{h(X(T)) > K}}}_{=\epsilon_s, \text{ Relative statistical error}} \nonumber
\end{align}

\begin{assump}{(Time-discretisation bias)}
	\label{ass:euler_bias}
	There exist positive constants $\mathcal{C}_1$ and $\alpha$ such that
	\begin{equation}
		\abs{\prob{h(X(T)) > K} - \prob{h(\bar{X}_{N_\ell}(T)) > K}} \leq \mathcal{C}_1 2^{-\alpha \ell} \cdot
	\end{equation}
	Under the standing assumptions, and a regular event boundary $\{x: h(x) - K = 0\}$ with $h \in \mathbb{C}^1(\mathbb{R}^d)$ and $\nabla h \neq 0$, one has $\alpha=1$ (see~\cite{Bally:1995aa,Bally:1995ab}).
\end{assump}
To analyse $\epsilon_r$, one easily obtains from~\eqref{eqn:mlmcisns_telescoping_identity}, 
\begin{equation*}
	\abs{\E{I_{L}(\mathbf{Z}_{-1})} - \E{\mathcal{A}_\mathrm{MLMCISNS}}} \leq \sum_{\ell=0}^{L} \abs{\E{(\bar{I}_{\ell}- \bar{\mathcal{I}}_{\ell-1})(\mathbf{Z}_{-1})} - \E{(I_{\ell} - I_{\ell-1})(\mathbf{Z}_{-1})}} \cdot
\end{equation*}
\begin{assump}{(Preintegration error)}
	\label{ass:quadrature_bias}
	There exist positive constants $\mathcal{C}_2$ and $q$, independent of $\ell$, $M_\text{Lag}$, and $\tol_\mathrm{RF}$, such that
	\begin{equation}
		\abs{\E{(\bar{I}_{\ell}- \bar{\mathcal{I}}_{\ell-1})(\mathbf{Z}_{-1})} - \E{(I_{\ell} - I_{\ell-1})(\mathbf{Z}_{-1})}} \leq \mathcal{C}_2 \left( M_\text{Lag}^{-\frac{q}{2}} + \tol_\mathrm{RF} \right),
	\end{equation}
	for any $\ell$. $q > 0$ is a fractional regularity parameter of the mapping $y \mapsto \mathbb{L}^{N_\ell}(y,\mathbf{Z}_{-1}) \rho(y)$ and $\tol_\mathrm{RF}$ is the tolerance of the Newton iteration method to solve~\eqref{eqn:root_finding} (i.e. $\abs{h(\chi_{N_L}(\bar{y}_{N_L}^*,\mathbf{z}_{-1})) - K} \leq \tol_\mathrm{RF}$). 
\end{assump}
Assuming asymptotic normality (using Lindeberg--Feller CLT~\cite{Ash:2000aa}), the relative statistical error constraint~\eqref{eqn:mlmc_stat_constraint} is satisfied if:
\begin{equation}
	\label{eqn:mlmcisns_var_constraint}
	\frac{\Var{\mathcal{A}_\mathrm{MLMCISNS}}}{\abs{\prob{h(X(T)) > K}}^2} \leq \frac{\theta^2 \tol_\mathrm{r}^2}{C_\nu^2},
\end{equation}
where $C_\nu$ is the $\left(1-\frac{\nu}{2}\right)$-quantile of the standard normal distribution, where
\begin{equation}
	\label{eqn:mlmcisns_est_variance}
	\Var{\mathcal{A}_\mathrm{MLMCISNS}} = \sum_{\ell=0}^L \frac{1}{M_\ell} \Var{\bar{I}_\ell - \bar{\mathcal{I}}_{\ell-1}} \cdot
\end{equation}
\begin{assump}{(Estimator variance)}
	\label{ass:mlmcisns_variance}
	There exist positive constants $\mathcal{C}_3$ and $\beta$ such that
	\begin{equation}
		\Var{\bar{I}_\ell - \bar{\mathcal{I}}_{\ell-1}} \leq \mathcal{C}_3 2^{-\beta \ell} \cdot
	\end{equation}
	This work does not prove Assumption~\ref{ass:mlmcisns_variance} from the standing assumptions. Establishing it requires coupled  analysis of the event boundary $\{y: h(\chi(y,z)) - K = 0\}$, the integrand~\eqref{eqn:smoothed_integrand}, and the preintegration error.
\end{assump}
The computational cost to generate one realisation of $\bar{I}_{\ell} $ comprises two parts: i) number of evaluations $N_\text{iter}$ of the function $h(\chi_{N_\ell}(\cdot,\mathbf{Z}_{-1}))$ required to solve the root-finding problem~\eqref{eqn:root_finding}, and ii) number of evaluations $M_\mathrm{Lag}$ of the function $\mathbb{L}^{N_\ell}(\cdot,\mathbf{Z}_{-1})$ required to evaluate the quadrature~\eqref{eqn:laguerre}. Each of the above function evaluations has cost $\order{N_\ell}$ to generate one SDE trajectory. Hence, the total cost to generate one realisation of $\bar{I}_{\ell} - \bar{\mathcal{I}}_{\ell-1}$ is:
\begin{equation}
	\label{eqn:mlmcisns_work}
	\mathcal{W}[\bar{I}_{\ell} - \bar{\mathcal{I}}_{\ell-1}] = \order{N_\ell \left(N_\text{iter} + M_\mathrm{Lag}\right)} \cdot
\end{equation}
Under sufficient smoothness of~\eqref{eqn:root_finding}, the Newton iteration procedure exhibits quadratic convergence~\footnote{If the error at the $n^\mathrm{th}$ iteration is denoted by $e_n :=\abs{h(\chi_{N_\ell}(\bar{y}_n,\mathbf{z}_{-1})) - K}$, where $\bar{y}_n$ is the $n^\mathrm{th}$-iterate of the root-finder, quadratic convergence implies $e_{n+1} = C \abs{e_n}^2$.}, leading to $N_\text{iter} = \order{\log(\tol_\mathrm{RF}^{-1})}$. In this work, we fix $\tol_\mathrm{RF}$ and $M_\mathrm{Lag}$ for all levels $\ell=0,1,\ldots,L$ heuristically depending on the prescribed relative error tolerance $\tol_\mathrm{r}$. Hence, the net computational cost of $\mathcal{A}_\mathrm{MLMCISNS}$ is:
\begin{equation}
	\label{eqn:mlmcisns_cost}
	\mathcal{W}[\mathcal{A}_\mathrm{MLMCISNS}] \leq \mathcal{C}_4 \left(\log(\tol_\mathrm{RF}^{-1}) + M_\mathrm{Lag}\right) \sum_{\ell=0}^L M_\ell N_\ell,
\end{equation}
for some positive constant $\mathcal{C}_4$. 

\begin{theorem}{(MLMC complexity with IS and Brownian-bridge preintegration)}
	\label{th:mlmcisns_complexity}
	Consider the estimator $\mathcal{A}_\mathrm{MLMCISNS}$~\eqref{eqn:mlmcisns_est}. Let Assumptions~\ref{ass:euler_bias},~\ref{ass:quadrature_bias} and~\ref{ass:mlmcisns_variance} hold. Let the positive constants $\alpha,\beta,q$ from Assumptions~\ref{ass:euler_bias},~\ref{ass:quadrature_bias} and~\ref{ass:mlmcisns_variance} be such that $\alpha \geq \frac{1}{2} \min (\beta,1)$. Then, for $\tol_\mathrm{r} < \exp{-1}$, there exist parameters $L$ and $\{M_\ell\}_{\ell=0}^L$ such that~\eqref{eqn:mc_tol} holds and the total computational cost is bounded by:
	\begin{equation}
		\label{eqn:mlmcisns_complexity}
		\mathcal{W}[\mathcal{A}_\mathrm{MLMCISNS}] \leq \mathcal{C}_5 \tol_\mathrm{r}^{-2- \frac{2}{q} - \max \left( 0, \frac{1 - \beta}{\alpha} \right)} \left( \log \tol_\mathrm{r}^{-1} \right)^{2 \times \mathbbm{1}_{\{\beta=1\}} + \frac{2}{q}},
	\end{equation}
	for some positive constant $\mathcal{C}_5$ independent of $\tol_\mathrm{r}$. $\mathcal{C}_5$, however, may depend on the target probability $\prob{h(X(T)) > K}$.
\end{theorem}

\begin{proof}
	See Appendix~\ref{app:proof} for the detailed proof.
\end{proof}


The exponent $q$ in~\eqref{eqn:mlmcisns_complexity} characterises the effective regularity of the preintegrand in~\eqref{eqn:smoothed_integrand} and hence the convergence rate of the Gauss--Laguerre approximation. For sufficiently smooth $\zeta$ and SDE flow of~\eqref{eqn:controlled_sde}, high-order algebraic convergence is possible. In practice, $q$ is problem-dependent and the preintegration error is controlled numerically.

The complexity exponent in~\eqref{eqn:mlmcisns_complexity} is independent of $d$ because $\zeta$ is constructed once in the offline stage. It is also independent of $d'$ because preintegration involves only a one-dimensional root solve and quadrature. However, the corresponding complexity constants and the cost of approximating $\zeta^*$ may grow substantially with $d$ and $d'$. The overall algorithm comprises two parts: i) off-line approximation of $\zeta^*$ defined in~\eqref{eqn:optimal_control}, and ii) on-line adaptive MLMC algorithm (see~\cite{Giles:2015aa} for algorithm details).


\section{Numerical experiments}
\label{sec:numerics}

The proposed estimator is tested on two examples: i) the one-dimensional logistic SDE with non-constant diffusion, and ii) a two-dimensional Langevin SDE with constant diffusion, to assess (i) variance reduction from IS, (ii) the effect of Brownian-bridge preintegration on MLMC variance decay, and (iii) the resulting computational complexity. Unless stated otherwise, the tolerance splitting parameter $\theta = 0.5$ and the prescribed confidence level $\nu = 0.05$. The IS function $\zeta^*$ is computed by numerically solving~\eqref{eqn:kbe_control} using finite differences. To ensure $\zeta^*$ is sufficiently smooth to satisfy Assumption~\ref{ass:mlmcisns_variance}, the terminal condition of the PDE~\eqref{eqn:kbe_control} is mollified. The finite difference mesh sizes and mollification parameter are chosen heuristically to ensure good IS variance reduction and variance decay rate of Assumption~\ref{ass:mlmcisns_variance}. The root-finding and quadrature parameters $\tol_\mathrm{RF}$ and $M_\text{Lag}$ are fixed across levels and chosen so that the preintegration error is negligible over the tested relative tolerance ($\tol_\mathrm{r}$) range.

\begin{example}{(One-dimensional logistic dynamics)}
	\label{ex:logistic}
	Let $X:[0,T] \times \Omega \rightarrow \mathbb{R}$ denote the state of the stochastic logistic process following the It\^o SDE:
	\begin{empheq}[left=\empheqlbrace, right = \cdot]{equation} 
			\label{eqn:logistic_sde}
			\begin{alignedat}{2}
					\dd X(t) &= r X(t) \left( 1 - X(t) \right) \dd t + \sigma X(t) \dd W(t), \quad t>0 \\
					X(0) &= x_0, 
			\end{alignedat}
	\end{empheq}
	$W:[0,T] \times \Omega \rightarrow \mathbb{R}$ is a standard one-dimensional Wiener process. The parameters are set to $r = 2.0$, $\sigma = 0.4$, $T = 1.0$, and $x_0 = 0.2$. The quantity of interest is $\prob{X(T) > K}$ for $K = 1.3$, giving $\prob{X(T) > K} \approx 6.57 \times 10^{-4}$.
\end{example}

\begin{example}{(Two-dimensional Langevin dynamics)}
	\label{ex:langevin}
	Let $[X,V]:[0,T] \times \Omega \rightarrow \mathbb{R}^2$ denote the position and velocity processes following the It\^o SDE:
	\begin{empheq}[left=\empheqlbrace, right = \cdot]{equation} 
			\label{eqn:langevin_sde}
			\begin{alignedat}{2}
					\dd X(t) &= V(t) \dd t \\
					\dd V(t) &= -\kappa V(t) \dd t - \nabla F(X(t)) \dd t + \sqrt{2 \kappa \tau} \dd W(t), \quad t>0 \\
					X(0) &= x_0, \quad V(0) = v_0
			\end{alignedat}
	\end{empheq}
	$W:[0,T] \times \Omega \rightarrow \mathbb{R}$ is a standard one-dimensional Wiener process. $F:\mathbb{R} \rightarrow \mathbb{R}$ is a potential function defined as $F(x) = \frac{x^2}{4} + \frac{1}{2+4x^2}$. The parameters are set to $\kappa = 2^{-5} \pi^2$, $\tau = 1.0$, $T = 1.0$, $x_0 = 0$, and $v_0 = 0$.  The quantity of interest is $\prob{V(T) > K}$ for $K=2.5$, giving $\prob{V(T) > K} \approx 1.33 \times 10^{-4}$.
\end{example}

\begin{figure}[h!]
    \centering
    \begin{subfigure}[b]{0.45\textwidth}
        \centering
        \includegraphics[width=\textwidth]{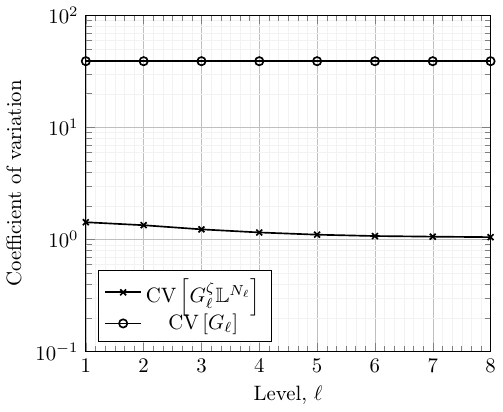}
        \caption{Example~\ref{ex:logistic}.}
        \label{fig:is_cov_logistic}
    \end{subfigure}
    \hfill
    \begin{subfigure}[b]{0.45\textwidth}
        \centering
        \includegraphics[width=\textwidth]{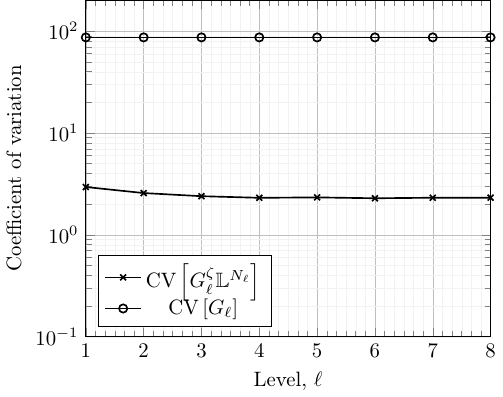}
        \caption{Example~\ref{ex:langevin}.}
        \label{fig:is_cov_langevin}
    \end{subfigure}
    \caption{Single-sample coefficient of variation, estimated with $M=10^4$ pilot samples with and without IS versus discretisation level $\ell$.}
    \label{fig:is_cov}
\end{figure}

Although Examples~\ref{ex:logistic} and~\ref{ex:langevin} do not satisfy all the standing assumptions, they are included to assess the empirical behaviour of the estimator beyond the sufficient theoretical conditions. Figure~\ref{fig:is_cov} demonstrates the effectiveness of IS for rare events. IS reduces the coefficient of variation by approximately a factor of $40$ and $50$ for Examples~\ref{ex:logistic} and~\ref{ex:langevin} respectively, across the tested levels. 

For both examples, numerical experiments comparing the separate and common-likelihood MLMC couplings exhibit comparable variance decay rates before preintegration. Since the common-likelihood construction preserves the same likelihood factor across the fine/coarse paths, as explained in Section~\ref{sec:mlmcis}, and is no more expensive asymptotically, the subsequent results use only the common-likelihood approach.

\begin{figure}[h!]
    \centering
    \begin{subfigure}[b]{0.45\textwidth}
        \centering
        \includegraphics[width=\textwidth]{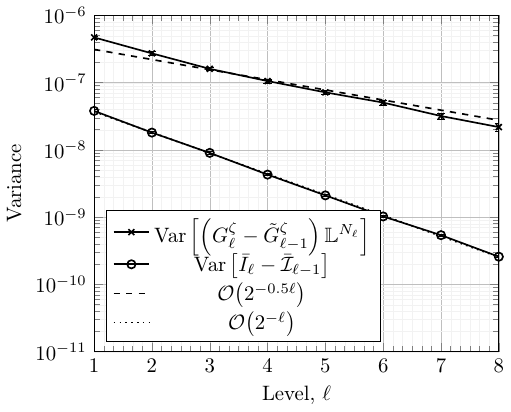}
        \caption{Example~\ref{ex:logistic}.}
        \label{fig:logistic_s3}
    \end{subfigure}
    \hfill
    \begin{subfigure}[b]{0.45\textwidth}
        \centering
        \includegraphics[width=\textwidth]{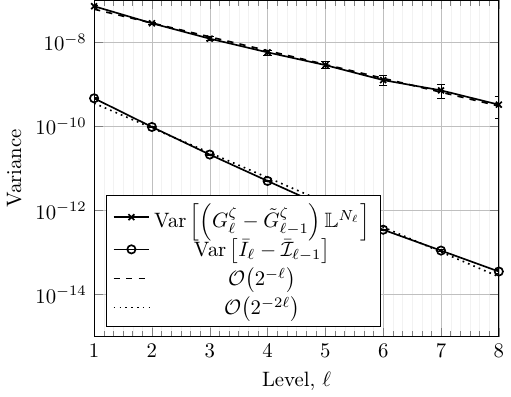}
        \caption{Example~\ref{ex:langevin}.}
        \label{fig:langevin_s3}
    \end{subfigure}
    \caption{Variance of MLMC level differences with IS (common-likelihood coupling) versus discretisation level $\ell$ with and without Brownian-bridge preintegration. Preintegration improves the observed variance decay from $\beta=0.5$ to $1$ for Example~\ref{ex:logistic} and from $1$ to $2$ for Example~\ref{ex:langevin}.}
    \label{fig:smoothing_var}
\end{figure}

Figure~\ref{fig:smoothing_var} provides numerical evidence that the Brownian-bridge preintegration procedure considerably reduces the level-difference variance and improves variance decay rates for Examples~\ref{ex:logistic} and~\ref{ex:langevin}. The observed rates for fixed preintegration parameters are summarised in Table~\ref{tab:summary}.

\begin{table}[h!]
\caption{Summary of numerical experiments on Examples~\ref{ex:logistic} and~\ref{ex:langevin}. Observed decay and complexity rates with fixed $M_\text{Lag}=16$ and $\tol_\mathrm{RF}=10^{-10}$ reported here.}
\label{tab:summary}
\begin{tabular*}{\textwidth}{@{\extracolsep\fill}lcccccc}
\toprule%
& \multicolumn{2}{@{}c@{}}{No preintegration} & \multicolumn{2}{@{}c@{}}{With preintegration} \\
\cmidrule{2-3}\cmidrule{4-5}%
Example & $(\alpha,\beta)$ & Complexity & $(\alpha,\beta)$ & Complexity \\
\midrule
Logistic & $(1,0.5)$ & $\order{\tol_\mathrm{r}^{-2.5}}$ & $(1,1)$ & $\order{\tol_\mathrm{r}^{-2} \left( \log \tol_\mathrm{r}^{-1} \right)^{2}}$\\
Langevin & $(1,1)$ & $\order{\tol_\mathrm{r}^{-2} \left( \log \tol_\mathrm{r}^{-1} \right)^2}$ & $(1,2)$ & $\order{\tol_\mathrm{r}^{-2}}$\\
\botrule
\end{tabular*}
\end{table} 

\begin{figure}[h!]
    \centering
    	\begin{subfigure}[b]{0.45\textwidth}
        \centering
        \includegraphics[width=\textwidth]{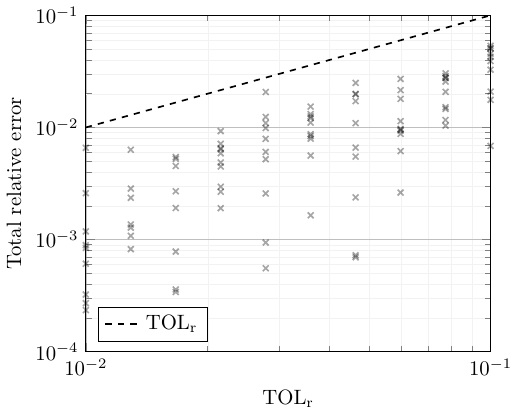}
        \caption{Estimated relative error of $\mathcal{A}_\mathrm{MLMCISNS}$ for different values of $\tol_\mathrm{r}$.}
        \label{fig:logistic_s4_error}
    \end{subfigure}
		\hfill\begin{subfigure}[b]{0.5\textwidth}
        \centering
        \includegraphics[width=\textwidth]{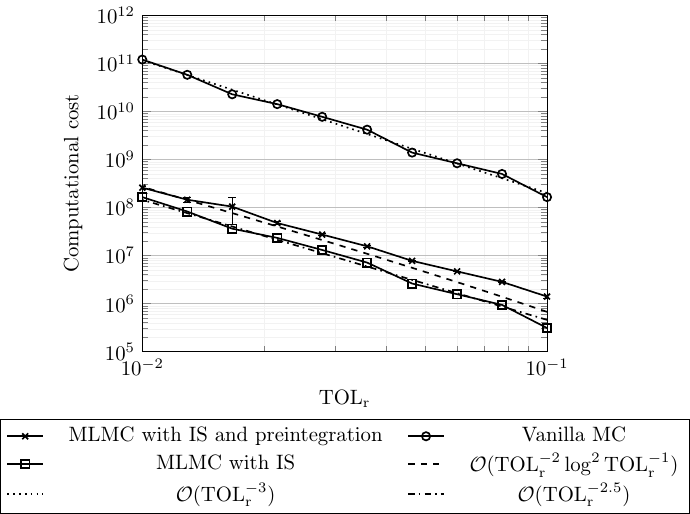}
        \caption{Average computational cost estimate for different values of $\tol_\mathrm{r}$.}
        \label{fig:logistic_s4_work}
    \end{subfigure}
    \caption{Example~\ref{ex:logistic}. Adaptive MLMC algorithm with IS and Brownian-bridge preintegration. Preintegration parameters are $\tol_\mathrm{RF} = 10^{-10}$ and $M_\text{Lag} = 16$.}
    \label{fig:mlmcisns_logistic}
\end{figure}

Figures~\ref{fig:mlmcisns_logistic}-\ref{fig:mlmcisns_langevin} report the results of running the adaptive MLMC algorithm (see Appendix~\ref{app:A1} for algorithm details) with IS and Brownian-bridge preintegration with $\tol_\mathrm{RF} = 10^{-10}$ and $M_\text{Lag} = 16$. Each reported adaptive MLMC result is obtained from independent runs; relative errors are measured against a reference MLMC estimate with $\tol_\mathrm{r}=0.5\%$, $\tol_\mathrm{RF} = 10^{-10}$, and $M_\text{Lag} = 16$. For both examples, the root-finding problem~\eqref{eqn:root_finding} was observed to have a unique root throughout the numerical experiments. The computational costs reported in Figures~\ref{fig:mlmcisns_logistic}-\ref{fig:mlmcisns_langevin} are defined as follows:
\begin{align*}
	&\text{MLMC with IS and preintegration} : \sum_{\ell=0}^L M_\ell N_\ell \left( N_\text{iter} + M_\mathrm{Lag} \right), \\
	&\text{MLMC with IS} : \sum_{\ell=0}^L M_\ell N_\ell, \qquad \text{Vanilla MC} : M_L N_L.
\end{align*}

\textbf{Example~\ref{ex:logistic}}. The observed decay rates are $\alpha=1$ and $\beta=1$ after Brownian-bridge preintegration, compared with $\beta=0.5$ without preintegration. Hence, Theorem~\ref{th:mlmcisns_complexity} predicts an MLMC complexity of $\order{\tol_\mathrm{r}^{-2-\frac{2}{q}} \left( \log \tol_\mathrm{r}^{-1} \right)^{2 + \frac{2}{q}}}$. Over the tested tolerance range, the online computational work observed in Figure~\ref{fig:logistic_s4_work} is consistent with the standard MLMC $\order{\tol_\mathrm{r}^{-2} \left( \log \tol_\mathrm{r}^{-1} \right)^2}$ complexity associated with $\beta=1$. This is a finite-range observation and does not remove the additional factor $\tol_\mathrm{r}^\frac{-2}{q} \left(\log \tol_\mathrm{r}^{-1}\right)^\frac{2}{q}$ in the theoretical complexity bound in Theorem~\ref{th:mlmcisns_complexity}. Figure~\ref{fig:logistic_s4_error} shows the adaptive estimator attains the prescribed relative tolerance, and its measured computational cost is consistent with the expected scaling. For $\tol_\mathrm{r}=10^{-2}$, vanilla MC is approximately $10^3$ times more expensive. At the tested tolerances, the additional quadrature and root-finding cost offsets the variance reduction in runtimes; the benefit is expected asymptotically through the improved complexity exponent.

\begin{figure}[h!]
    \centering
    	\begin{subfigure}[b]{0.45\textwidth}
        \centering
        \includegraphics[width=\textwidth]{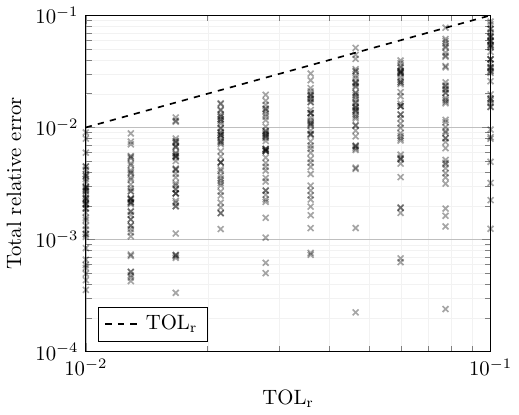}
        \caption{Estimated relative error of $\mathcal{A}_\mathrm{MLMCISNS}$ for different values of $\tol_\mathrm{r}$.}
        \label{fig:langevin_s4_error}
    \end{subfigure}
		\hfill\begin{subfigure}[b]{0.5\textwidth}
        \centering
        \includegraphics[width=\textwidth]{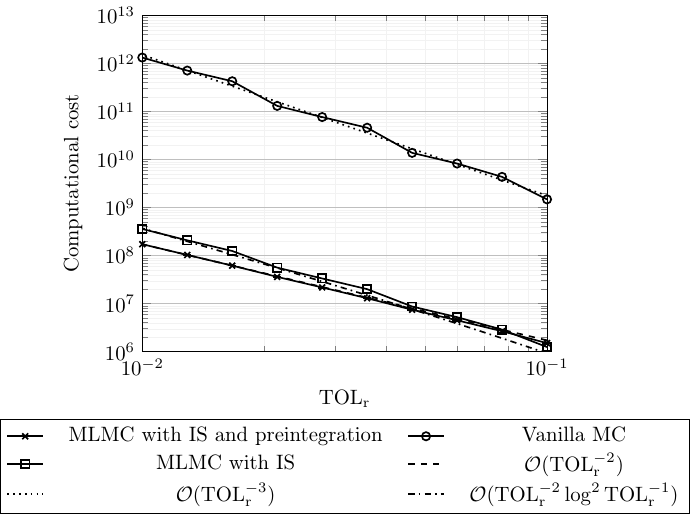}
        \caption{Average computational cost estimate for different values of $\tol_\mathrm{r}$.}
        \label{fig:langevin_s4_work}
    \end{subfigure}
    \caption{Example~\ref{ex:langevin}. Adaptive MLMC algorithm with IS and Brownian-bridge preintegration. Preintegration parameters are $\tol_\mathrm{RF} = 10^{-10}$ and $M_\text{Lag} = 16$.}
    \label{fig:mlmcisns_langevin}
\end{figure}

\textbf{Example~\ref{ex:langevin}}. The observed rates are $\alpha=1$ and $\beta=2$ after preintegration, compared with $\beta=1$ without it. Thus, Theorem~\ref{th:mlmcisns_complexity} predicts $\order{\tol_\mathrm{r}^{-2-\frac{2}{q}} \left( \log \tol_\mathrm{r}^{-1} \right)^{\frac{2}{q}}}$ complexity. The measured computational cost is consistent with $\order{\tol_\mathrm{r}^{-2}}$ scaling over the tested tolerance range, while vanilla MC is approximately $10^4$ times more expensive for $\tol_\mathrm{r}=10^{-2}$. A clear reduction in the observed computational cost with preintegration is observed at the tested tolerances for this example.

\section{Conclusion}
\label{sec:conclusion}

This work proposed an MLMC estimator for rare-event probabilities combining path-space importance sampling, common-likelihood coupling, and Brownian-bridge preintegration. Under Assumptions~\ref{ass:euler_bias}-\ref{ass:mlmcisns_variance}, the analysis showed that preintegration restores the MLMC variance decay lost by the discontinuous indicator, up to the finite quadrature accuracy, while IS controls the rare-event coefficient of variation. Numerical experiments confirmed substantial variance reduction and recovered $\beta=1$ and $\beta=2$ rates for Examples~\ref{ex:logistic} and~\ref{ex:langevin} respectively. However, the practical computational benefit depends on the computational cost of root-finding, quadrature, and construction of $\zeta$ for IS. Future work will establish sufficient conditions for Assumptions~\ref{ass:quadrature_bias} and~\ref{ass:mlmcisns_variance} for general SDEs, and construct efficient high-dimensional IS schemes.

\begin{appendices}

\section{Proof of Thoerem~\ref{th:mlmcisns_complexity}}
\label{app:proof}

Introduce the notation $p := \prob{h(X(T)) > K}$ for convenience. Using~\eqref{eqn:mlmcisns_error_decomp}, the following more restrictive error constraints are imposed on $\mathcal{A}_\mathrm{MLMCISNS}$ instead of~\eqref{eqn:mc_tol}.
\begin{align}
	 \label{eqn:mlmcisns_time_bias_constraint}
	&\epsilon_b \leq \frac{1-\theta}{2} \tol_\mathrm{r}, \\
	\label{eqn:mlmcisns_preint_bias_constraint}
	&\epsilon_r \leq \frac{1-\theta}{2} \tol_\mathrm{r}, \\
	\label{eqn:mlmcisns_staterr_constraint}
	&\prob{\epsilon_s \geq \theta \tol_\mathrm{r}} \leq \nu \cdot
\end{align}
A suitable choice of $L \in \mathbb{R}$ that satisfies~\eqref{eqn:mlmcisns_time_bias_constraint} is found by using Assumption~\ref{ass:euler_bias}:
	\begin{align*}
		\epsilon_b \leq \mathcal{C}_1 2^{-\alpha L} \stackrel{!}{=} \frac{1-\theta}{2} \tol_\mathrm{r} \Rightarrow L = \frac{1}{\alpha} \log \left( \frac{2 \mathcal{C}_1}{(1-\theta) \tol_\mathrm{r} p} \right) \cdot
	\end{align*}
In practice, $\lceil L \rceil$ levels are used. A suitable choice of the numerical preintegration parameters that satisfies~\eqref{eqn:mlmcisns_preint_bias_constraint} is found by using Assumption~\ref{ass:quadrature_bias}:
	\begin{equation*}
		\epsilon_r \leq \sum_{\ell=1}^L \mathcal{C}_2 \left( M_\text{Lag}^{-\frac{q}{2}} + \tol_\mathrm{RF} \right) = L \mathcal{C}_2 \left( M_\text{Lag}^{-\frac{q}{2}} + \tol_\mathrm{RF} \right) \stackrel{!}{=} \frac{1-\theta}{2} \tol_\mathrm{r} \cdot
	\end{equation*}
A sufficient choice of $M_\text{Lag} \in \mathbb{R}$ that satisfies~\eqref{eqn:mlmcisns_preint_bias_constraint} is given by,
	\begin{align}
		\label{eqn:complexity_optimal_Mlag}
		M_\text{Lag} = \left( \frac{4 L \mathcal{C}_2}{(1-\theta) \tol_\mathrm{r} p} \right)^\frac{2}{q} = \left( \frac{4 \mathcal{C}_2 \log \left( \frac{2 \mathcal{C}_1}{(1-\theta) \tol_\mathrm{r} p} \right)}{\alpha (1-\theta) \tol_\mathrm{r} p} \right)^\frac{2}{q} \cdot
	\end{align}
In practice, $\lceil M_\text{Lag} \rceil$ quadrature points are used at all levels. A sufficient choice of $\tol_\mathrm{RF} \geq 0$ that satisfies~\eqref{eqn:mlmcisns_preint_bias_constraint} is given by,
	\begin{equation*}
		0 \leq \tol_\mathrm{RF} = \frac{(1-\theta) \tol_\mathrm{r} p}{4 \mathcal{C}_2 L} \cdot
	\end{equation*}
Under the quadratic convergence of the Newton iteration root-finder, the number of function evaluations required for the Newton iteration root-finder to achieve the prescribed tolerance $\tol_\mathrm{RF}$ is $N_\text{iter} \approx \mathcal{C}_\mathrm{RF} \log \tol_\mathrm{RF}^{-1}$. This implies:
\begin{equation}
	\label{eqn:complexity_optimal_Niter}
		N_\text{iter} = \mathcal{C}_\mathrm{RF} \log \left( \frac{4 \mathcal{C}_2 \log \left( \frac{2 \mathcal{C}_1}{(1-\theta) \tol_\mathrm{r} p} \right)}{\alpha (1-\theta) \tol_\mathrm{r} p} \right) \cdot
\end{equation}
In practice, $\lceil N_\text{iter} \rceil$ would be the actual number of iterations. For a given level $L$, the optimal $\{M_\ell\}_{\ell=0}^L$ are determined, minimising the total computational cost~\eqref{eqn:mlmcisns_cost} subject to the variance constraint~\eqref{eqn:mlmcisns_var_constraint}:
\begin{align}
	\label{eqn:complexity-optimisation}
		&\min_{\{M_\ell\}_{\ell=0}^L} \mathcal{C}_4 \left( M_0 N_0 + \sum_{\ell=1}^L M_\ell N_\ell (M_\text{Lag} + N_\text{iter}) \right) \\
		\text{s.t.} &\frac{V_0}{M_0} + \sum_{\ell=1}^L \frac{V_\ell}{M_\ell} \approx \left( \frac{\theta \tol_\mathrm{r} p}{C_\nu} \right)^2 \nonumber \cdot
\end{align}
The implemented estimator employs the standard IS estimator at level $\ell=0$ and the IS estimator with Brownian-bridge preintegration for the level differences at levels $\ell=1,\ldots,L$. Hence, $V_0 := \Var{G_0^\zeta}$ and $V_\ell := \Var{\bar{I}_\ell - \bar{\mathcal{I}}_{\ell-1}}$ for $\ell=1,\ldots,L$. The solution to \eqref{eqn:complexity-optimisation} in $\mathbb{R}^+$ using the Lagrange multiplier method for constrained optimisation yields the following:
	\begin{align}
		\mathcal{M}_0 &= \left( \frac{C_\nu}{\theta \tol_\mathrm{r} p} \right)^2 \sqrt{\frac{V_0}{N_0}} \left( \sqrt{V_0 N_0} + \sum_{\ell=1}^L \sqrt{(M_\text{Lag} + N_\text{iter}) V_\ell N_\ell} \right) \nonumber \\
		\label{eqn:complexity_optimal_soln_real}
		\mathcal{M}_\ell &= \left( \frac{C_\nu}{\theta \tol_\mathrm{r} p} \right)^2 \sqrt{\frac{V_\ell}{N_\ell}} \left( \sqrt{V_0 N_0} + \sum_{\ell=1}^L \sqrt{(M_\text{Lag} + N_\text{iter}) V_\ell N_\ell} \right) \cdot
	\end{align}	
	In practice, natural numbers are employed for $\{M_\ell\}_{\ell=0}^L$. Therefore, to guarantee at least one $M_\ell$ for each $\ell$, the following quasi-optimal solution to \eqref{eqn:complexity-optimisation} is employed:
	\begin{equation}
	\label{eqn:complexity_optimal_soln}
		M_0 = \lceil \mathcal{M}_0 \rceil, \quad M_\ell = \lceil \mathcal{M}_\ell \rceil \cdot
	\end{equation}
	Using \eqref{eqn:complexity_optimal_soln}, the estimator's computational cost is bounded as follows:
	\begin{align}
		\mathcal{W}[\mathcal{A}_\mathrm{MLMCISNS}] &\leq \mathcal{C}_4 (\mathcal{M}_0 + 1) N_0 + \mathcal{C}_4 \sum_{\ell=1}^L(\mathcal{M}_\ell + 1) N_\ell (2 + M_\text{Lag} + N_\text{iter}) \nonumber \\
		&= \mathcal{C}_4 \underbrace{\left( \mathcal{M}_0 N_0 + \sum_{\ell=1}^L \mathcal{M}_\ell N_\ell (2 + M_\text{Lag} + N_\text{iter}) \right)}_{=\mathcal{W}_1(L)} \nonumber \\
		\label{eqn:complexity_step1}
		&\quad + \mathcal{C}_4 \underbrace{\left( N_0 + \sum_{\ell=1}^L N_\ell (2 + M_\text{Lag} + N_\text{iter}) \right)}_{=\mathcal{W}_2(L), \text{ cost of one sample per level}} \cdot
	\end{align}
	In~\eqref{eqn:complexity_step1}, the identity $\lceil x \rceil \leq x + 1$ for $x \geq 0$ is used. Substituting \eqref{eqn:complexity_optimal_soln_real} in \eqref{eqn:complexity_step1} yields, 
	\begin{align}
		&\mathcal{W}[\mathcal{A}_\mathrm{MLMCISNS}] \leq \mathcal{C}_4 \left( \frac{C_\nu}{\theta \tol_\mathrm{r} p} \right)^2 \left( \sqrt{V_0 N_0} + \sum_{\ell=1}^L \sqrt{(2 + M_\text{Lag} + N_\text{iter}) V_\ell N_\ell} \right)^2 \nonumber \\
		&\quad + \mathcal{C}_4 \left( N_0 + \sum_{\ell=1}^L N_\ell (2 + M_\text{Lag} + N_\text{iter}) \right) \nonumber \\
		&\leq \mathcal{C}_4 N_0 \left( \frac{C_\nu}{\theta \tol_\mathrm{r} p} \right)^2 \left( \underbrace{ \sqrt{V_0} + \sqrt{\mathcal{C}_3  (2 + M_\text{Lag} + N_\text{iter})} \sum_{\ell=1}^L 2^{-\frac{(\beta-1)\ell}{2}}}_{=\tilde{\mathcal{W}}_1(L)} \right)^2 \nonumber \\
		\label{eqn:complexity_step2}
		&\quad + \mathcal{C}_4 N_0  \underbrace{\left( 1 + (2 + M_\text{Lag} + N_\text{iter}) \sum_{\ell=1}^L 2^\ell \right)}_{=\tilde{\mathcal{W}}_2(L)} \cdot
	\end{align}
In~\eqref{eqn:complexity_step2}, Assumption~\ref{ass:mlmcisns_variance} and the MLMC hierarchy $N_\ell = N_0 \times 2^\ell$ were employed. Using \eqref{eqn:complexity_optimal_Mlag} and \eqref{eqn:complexity_optimal_Niter} and that $0 < \tol_\mathrm{r} \leq \frac{1}{e}$, the following bound holds:
	\begin{align*}
		&2 + M_\text{Lag} + N_\text{iter} = 2 + \left( \frac{4 \mathcal{C}_2 \log \left( \frac{2 \mathcal{C}_1}{(1-\theta) \tol_\mathrm{r} p} \right)}{\alpha (1-\theta) \tol_\mathrm{r} p} \right)^\frac{2}{q} + \mathcal{C}_\mathrm{RF} \log \left( \frac{4 \mathcal{C}_2 \log \left( \frac{2 \mathcal{C}_1}{(1-\theta) \tol_\mathrm{r} p} \right)}{\alpha (1-\theta) \tol_\mathrm{r} p} \right) \\
		&\leq \mathfrak{A} \tol_\mathrm{r}^{-\frac{2}{q}} \left( \log \tol_\mathrm{r}^{-1} \right)^\frac{2}{q} +  (\mathfrak{B}+3) \log \tol_\mathrm{r}^{-1} + \log \log \tol_\mathrm{r}^{-1} \cdot
	\end{align*}
	where 
	\begin{align*}
		\mathfrak{A} := \left[ \frac{4 \mathcal{C}_2}{\alpha (1-\theta) p} \left(1 + \log \frac{2 \mathcal{C}_1}{(1-\theta)p} \right) \right]^\frac{2}{q}, \quad \mathfrak{B} &:= \log  \frac{4 \mathcal{C}_2}{\alpha (1-\theta) p} + \log \left( 1 + \frac{2 \mathcal{C}_1}{(1-\theta)p} \right) \cdot
	\end{align*}
Moreover, $\log \tol_\mathrm{r}^{-1} \geq 1$ implies that $\log \tol_\mathrm{r}^{-1} \geq \log \log \tol_\mathrm{r}^{-1}$. Hence,
	\begin{equation*}
		2 + M_\text{Lag} + N_\text{iter} \leq \mathfrak{A} \tol_\mathrm{r}^{-\frac{2}{q}} \left( \log \tol_\mathrm{r}^{-1} \right)^\frac{2}{q} +  (\mathfrak{B}+4) \log \tol_\mathrm{r}^{-1} \cdot
	\end{equation*}
	Next, consider the following ratio:
	\begin{equation*}
		\frac{\log \tol_\mathrm{r}^{-1}}{\tol_\mathrm{r}^{-\frac{2}{q}} \left( \log \tol_\mathrm{r}^{-1} \right)^\frac{2}{q}} = \left( \log \tol_\mathrm{r}^{-1} \right)^{1-\frac{2}{q}} \exp \left( -\frac{2 \log \tol_\mathrm{r}^{-1}}{q} \right) < \mathcal{C}_q,
	\end{equation*}
	where $\mathcal{C}_q := \sup_{x \geq 1} x^{1-\frac{2}{q}} \exp \left( -\frac{2x}{q} \right) < \infty$. This holds because $\log \tol_\mathrm{r}^{-1} \geq 1$ and the exponential decay dominates the polynomial growth. This implies the final bound:
	 \begin{equation}
	 \label{eqn:term1_factor1_bound}
	 	2 + M_\text{Lag} + N_\text{iter} \leq \left( \mathfrak{A} + \mathcal{C}_q (\mathfrak{B}+4) \right) \tol_\mathrm{r}^{-\frac{2}{q}} \left( \log \tol_\mathrm{r}^{-1} \right)^\frac{2}{q} \cdot
	 \end{equation}
Standard MLMC analysis (for example, in~\cite[Theorem 2.1]{Giles:2008aa}) gives the following bound for the geometric series:
	\begin{equation}
	\label{eqn:term1_factor2_bound}
		\sum_{\ell=1}^L 2^{-\frac{(\beta-1)\ell}{2}} \leq \max (\mathfrak{D},\mathfrak{E},\mathfrak{F}) \tol_\mathrm{r}^{-\max\left(0,\frac{1-\beta}{2\alpha}\right)} \left( \log \tol_\mathrm{r}^{-1} \right)^{\mathbbm{1}_{\{\beta = 1\}}},
	\end{equation}
	where 
	\begin{align*}
		\mathfrak{D} := \left( \frac{2 \mathcal{C}_1}{(1-\theta)p} \right)^\frac{1-\beta}{2 \alpha}, \quad \mathfrak{E} := \left( 1 + \log \frac{2 \mathcal{C}_1}{(1-\theta)p} \right), \quad \mathfrak{F} := \frac{2^{-\frac{\beta-1}{2}}}{1 - 2^{-\frac{\beta-1}{2}}} \cdot 
	\end{align*}
	Using \eqref{eqn:term1_factor1_bound} and \eqref{eqn:term1_factor2_bound}, $\tilde{\mathcal{W}}_1(L)$ is bounded by:
	\begin{equation}
	\label{eqn:complexity_w1_bound}
		\tilde{\mathcal{W}}_1(L) \leq \mathfrak{C} \tol_\mathrm{r}^{-\frac{2}{2q} - \max\left(0,\frac{1-\beta}{2\alpha}\right)} \left( \log \tol_\mathrm{r}^{-1} \right)^{\frac{2}{2q}+\mathbbm{1}_{\{\beta = 1\}}},
	\end{equation}
	where $\mathfrak{C} := \sqrt{V_0} + \max (\mathfrak{D},\mathfrak{E},\mathfrak{F}) \sqrt{\mathfrak{A} + \mathcal{C}_q (\mathfrak{B}+4)}$. Next, let us analyse $\tilde{\mathcal{W}}_2(L)$:
	\begin{equation*}
		\tilde{\mathcal{W}}_2(L) = 1 + (2 + M_\text{Lag} + N_\text{iter}) \sum_{\ell=1}^L 2^\ell \cdot
	\end{equation*}
To bound $\tilde{\mathcal{W}}_2(L)$, a simple calculation yields:
	\begin{equation}
	\label{eqn:term2_factor1_bound}
		\sum_{\ell=1}^L 2^\ell = 2 (2^L - 1) \leq 2 \cdot 2^L = \mathfrak{G} \tol_\mathrm{r}^{-\frac{1}{\alpha}},
	\end{equation}
where $\mathfrak{G} := 2 \left( \frac{2 \mathcal{C}_1}{(1-\theta)p} \right)^\frac{1}{\alpha}$. Equations \eqref{eqn:term1_factor1_bound} and \eqref{eqn:term2_factor1_bound} together with $0 < \tol_\mathrm{r} \leq \frac{1}{e}$  give the following bound:
	\begin{equation}
	\label{eqn:complexity_w2_bound}
		\tilde{\mathcal{W}}_2(L) \leq \left(1 + \mathfrak{G} (\mathfrak{A} + \mathcal{C}_q (\mathfrak{B}+4)) \right) \tol_\mathrm{r}^{-\frac{2}{q} - \frac{1}{\alpha}} \left( \log \tol_\mathrm{r}^{-1} \right)^{\frac{2}{q}} \cdot
	\end{equation}
Inserting the bounds \eqref{eqn:complexity_w1_bound} and \eqref{eqn:complexity_w2_bound} into \eqref{eqn:complexity_step2}, we get the following bound:
	\begin{align*}
		\mathcal{W}[\mathcal{A}_\mathrm{MLMCISNS}] &\leq \mathcal{C}_4 N_0 \left( \frac{C_\nu \mathfrak{C}}{\theta p} \right)^2 \tol_\mathrm{r}^{-2-\frac{2}{q} - \max\left(0,\frac{1-\beta}{\alpha}\right)} \left( \log \tol_\mathrm{r}^{-1} \right)^{\frac{2}{q}+2 \times \mathbbm{1}_{\{\beta = 1\}}} \\
		&\quad + \mathcal{C}_4 N_0  \left(1 + \mathfrak{G} (\mathfrak{A} + \mathcal{C}_q (\mathfrak{B}+4)) \right) \tol_\mathrm{r}^{-\frac{2}{q} - \frac{1}{\alpha}} \left( \log \tol_\mathrm{r}^{-1} \right)^{\frac{2}{q}} \cdot
	\end{align*}
	The condition $\alpha \geq \frac{1}{2} \min (1,\beta)$ ensures that first term dominates the second term in the sum, giving the desired complexity result with the positive constant:
	\begin{equation*}
		\mathcal{C}_5 := \mathcal{C}_4 N_0 \left[ \left( \frac{C_\nu \mathfrak{C}}{\theta p} \right)^2 + \left(1 + \mathfrak{G} (\mathfrak{A} + \mathcal{C}_q (\mathfrak{B}+4)) \right) \right] \cdot
	\end{equation*}		


\section{Implementation details}
\label{app:A1}

\subsection{Numerically estimating IS measure change}

\subsubsection{Example~\ref{ex:logistic}}

Following Proposition~\ref{prop:optimal_is}, the optimal IS measure change is derived by solving the following Kolmogorov backward PDE corresponding to the SDE dynamics~\eqref{eqn:logistic_sde}:
\begin{empheq}[left=\empheqlbrace, right = \cdot]{equation} 
    \label{eqn:logistic_kbe}
    \begin{alignedat}{2}
        &\frac{\partial u}{\partial t}(t,x) + rx(1-x) \frac{\partial u}{\partial x}(t,x) + \frac{\sigma^2 x^2}{2} \frac{\partial^2 u}{\partial x^2} (t,x) = 0, \quad (t,x) \in [0,T) \times \mathbb{R}^+ \\
        &u(T,x) = \mathbbm{1}_{\{h(x)>K\}}, \quad x \in \mathbb{R}^+,
    \end{alignedat}
\end{empheq}
with the optimal IS function $\zeta^*$ defined by:
\begin{equation*}
	\zeta^*(t,x) = \sigma x \frac{\partial}{\partial x} \log u(t,x), \quad \forall (t,x) \in [0,T) \times \mathbb{R}^+ \cdot
\end{equation*}
Table~\ref{tab:logistic_is_details} lists the parameters used to solve~\eqref{eqn:logistic_kbe} numerically to obtain the results discussed in Section~\ref{sec:numerics}.

\begin{table}[h!]
	\begin{tabular}{|c|c|}
	\hline 
	Numerical domain & $[0,1] \times [0,3]$ \\ 
	\hline 
	Boundary condition & Non-reflective at $x=3$ \\ 
	\hline 
	Time grid & Uniform with 3000 time steps \\ 
	\hline 
	Spatial grid & Uniform with 3000 grid points \\ 
	\hline 
	Discretisation scheme & Upwind finite-difference with Crank-Nicolson time-stepping \\ 
	\hline 
	Terminal condition mollification & Sigmoid $\frac{1}{2} \left( 1 + \tanh \left( \frac{h(x)-K}{\epsilon} \right) \right)$ with $\epsilon = 0.08$  \\ 
	\hline 
	Interpolation & Linear \\ 
	\hline 
	Extrapolation outside domain & Nearest grid point value \\ 
	\hline 
	$\nabla u$ evaluation & First-order finite-difference \\ 
	\hline 
	\end{tabular}
	\caption{IS implementation details for numerical results for Example~\ref{ex:logistic} displayed in Section~\ref{sec:numerics}.}
	\label{tab:logistic_is_details} 
\end{table}

\subsubsection{Example~\ref{ex:langevin}}

The optimal IS measure change is derived by solving the following Kolmogorov backward PDE corresponding to the SDE dynamics~\eqref{eqn:langevin_sde}
\begin{empheq}[left=\empheqlbrace, right = \cdot]{equation} 
    \label{eqn:langevin_kbe}
    \begin{alignedat}{2}
        &\frac{\partial u}{\partial t}(t,x,v) + v \frac{\partial u}{\partial x}(t,x,v) + (-F'(x) - \kappa v) \frac{\partial u}{\partial v}(t,x,v) \\
        &\qquad + \kappa \tau \frac{\partial^2 u}{\partial v^2} (t,x,v) = 0, \quad (t,x,v) \in [0,T) \times \mathbb{R}^2 \\
        &u(T,x,v) = \mathbbm{1}_{\{h(x,v)>K\}}, \quad (x,v) \in \mathbb{R}^2,
    \end{alignedat}
\end{empheq}
with the optimal IS function $\zeta^*$ defined by:
\begin{equation*}
	\zeta^*(t,x,v) = \sqrt{2 \kappa \tau} \frac{\partial}{\partial v} \log u(t,x,v), \quad \forall (t,x,v) \in [0,T) \times \mathbb{R}^2 \cdot
\end{equation*}
Table~\ref{tab:langevin_is_details} lists the parameters used to solve~\eqref{eqn:langevin_kbe} numerically to obtain the results discussed in Section~\ref{sec:numerics}.

\begin{table}[h!]
	\begin{tabular}{|c|c|}
	\hline 
	Numerical domain & $[0,1] \times [-5,5] \times [-5,5]$ \\ 
	\hline 
	Boundary condition & Non-reflective at all spatial boundaries \\ 
	\hline 
	Time grid & Uniform with $300$ time steps \\ 
	\hline 
	Spatial grid & Uniform with $200 \times 200$ grid points \\ 
	\hline 
	Discretisation scheme & Upwind finite-difference with Crank-Nicolson time-stepping \\ 
	\hline 
	Terminal condition mollification & Sigmoid $\frac{1}{2} \left( 1 + \tanh \left( \frac{h(x,v)-K}{\epsilon} \right) \right)$ with $\epsilon = 1.28$  \\ 
	\hline 
	Interpolation & Linear \\ 
	\hline 
	Extrapolation outside domain & Nearest grid point value \\ 
	\hline 
	$\nabla u$ evaluation & First-order finite-difference \\ 
	\hline 
	\end{tabular}
	\caption{IS implementation details for numerical results for Example~\ref{ex:langevin} displayed in Section~\ref{sec:numerics}.}
	\label{tab:langevin_is_details} 
\end{table}

\subsection{Adaptive MLMC algorithm}

The results in Section~\ref{sec:numerics} employ the online adaptive MLMC algorithm from~\cite{Giles:2015aa}, summarised in Algorithm~\ref{alg:mlmc-is-ns-adaptive}. The parameters used for both examples are: $\theta=0.5$, $C_\nu = 1.96$, $\bar{M} = 100$, $\tilde{M} = 100$, $M_\text{Lag} = 16$, $\tol_\mathrm{RF} = 10^{-10}$, and $N_0 = 8$. This work uses the MATLAB Gauss--Laguerre quadrature implementation of~\cite{VanDamme:2026aa}. Moreover, the numerical root-solver of~\eqref{eqn:root_finding} employs the following initialisation procedure: the value of the previous root-solve, for a given $\mathbf{Z}_{-1}$, is taken as the default initial value. However, if there was no previous solve for this realisation of $\mathbf{Z}_{-1}$ the initial value is set as $0$. 

\begin{algorithm}[h!]
\caption{Adaptive MLMC with IS and Brownian bridge preintegration}
\label{alg:mlmc-is-ns-adaptive}
	\begin{algorithmic}[1]
		\State \textbf{Inputs:} $\tol_\mathrm{r}$, $\theta$, $C_\nu$, $\bar{M}$, $\tilde{M}$, $M_\text{Lag}$, $N_0$, $\tol_\mathrm{RF}$, IS function $\zeta$, $L=1$.
	    \State Initialise levels $\ell=0,1$ with $N_\ell=N_0 \times 2^\ell$.
	    \State Draw $\bar{M}$ pilot samples on each level and estimate level-difference means $\{\widehat{Y}_\ell\}_{\ell=0}^L$ and variances $\{\widehat{V}_\ell\}_{\ell=0}^L$.
	    \State Set $\widehat{Q}_L=\sum_{\ell=0}^L \widehat{Y}_\ell$ and $\mathrm{TOL}_S= \frac{\theta \tol_\mathrm{r} \hat{Q}_L}{C_\nu}$ for $L=1$.
	    \State Compute the optimal sample numbers $M_\ell = \left\lceil\mathrm{TOL}_S^{-2} \sqrt{\frac{\widehat{V}_\ell}{N_\ell}} \sum_{j=0}^L \sqrt{\widehat{V}_j N_j} \right\rceil$.
	    \While{additional samples are required}
	       \State Generate the missing samples on each level and update $\{\widehat{Y}_\ell\}_{\ell=0}^L$, $\{\widehat{V}_\ell\}_{\ell=0}^L$, and $\{M_\ell\}_{\ell=0}^L$.
	        \State Recompute $\widehat{Q}_L$, $\mathrm{TOL}_S$, and the optimal $\{M_\ell\}_{\ell=0}^L$.
	        \If{no significant change in $\{M_\ell\}_{\ell=0}^L$}
	            \State Estimate the relative bias by $\widehat{B}_L = \max_{j=0,\ldots,\min(2,L-1)} \frac{|\widehat{Y}_{L-j}|}{2^{\alpha j}}.$
	            \If{$\widehat{B}_L>(1-\theta)\mathrm{TOL}_\mathrm{r}\,\widehat{Q}_L$}
	                \State Add a new level $L\gets L+1$ and initialise its variance using $\tilde{M}$ pilot samples.
	            \EndIf
	        \EndIf
	    \EndWhile
		\State \textbf{Output:} $\widehat{Q}_L$.
	\end{algorithmic}
\end{algorithm}


\section{Further numerical results}
\label{app:A2}

\begin{figure}[h!]
    \centering
    \begin{subfigure}[b]{0.45\textwidth}
        \centering
        \includegraphics[width=\textwidth]{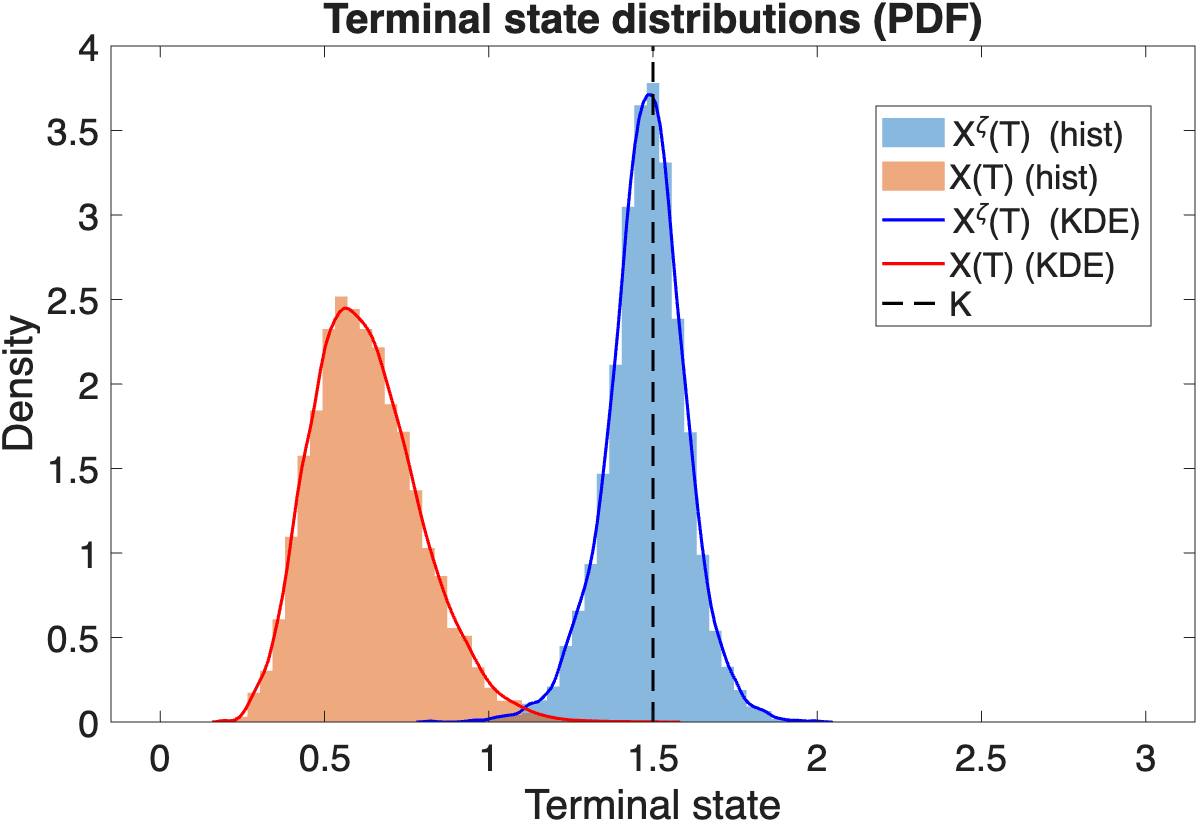}
        \caption{Finite-sample ($M=10^4$) distribution of $X(T)$ with and without IS. "hist" stands for histogram and KDE stands for kernel density estimator.}
        \label{fig:logistic_s1_dist}
    \end{subfigure}
    \hfill
    \begin{subfigure}[b]{0.45\textwidth}
        \centering
        \includegraphics[width=\textwidth]{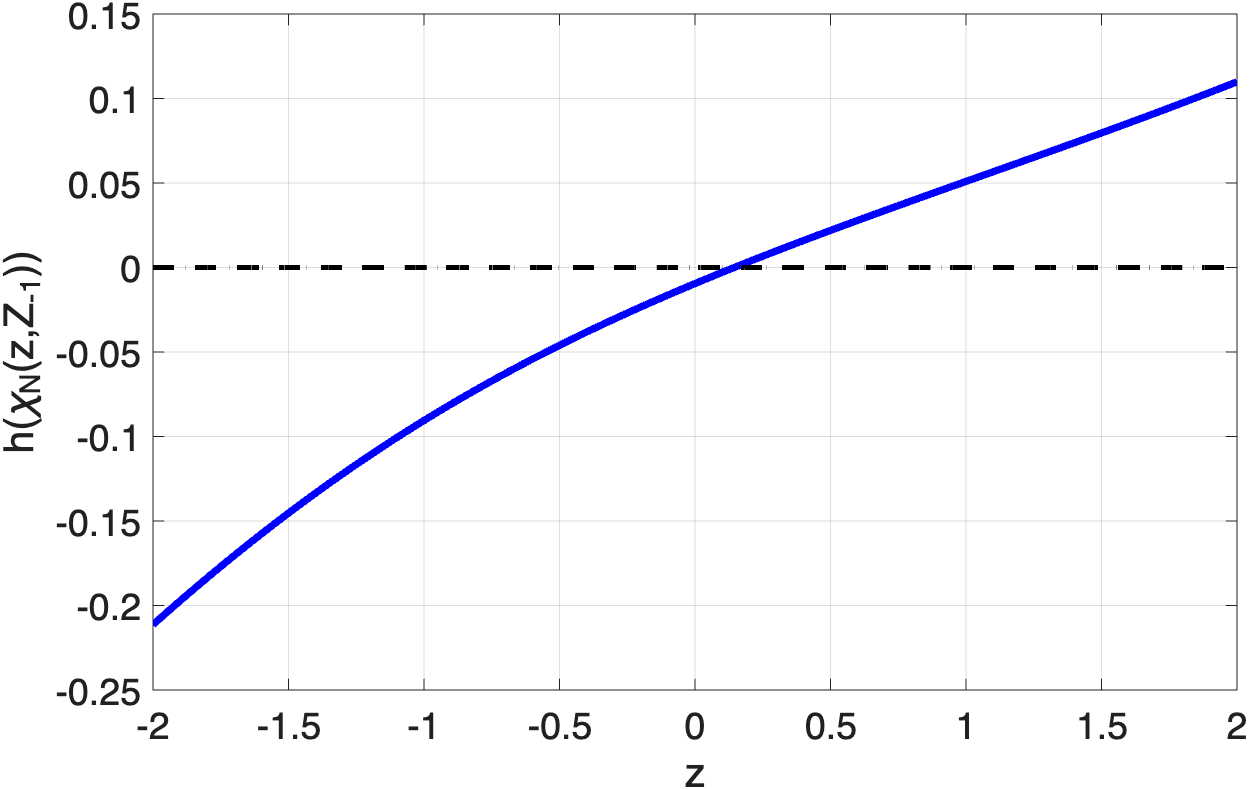}
        \caption{Graph of~\eqref{eqn:root_finding} for one realisation of $\mathbf{Z}_{-1}$ for $N = 128$.}
        \label{fig:logistic_s4_root}
    \end{subfigure}
    \caption{Implementation details of MLMC estimator with IS and numerical preintegration for Example~\ref{ex:logistic}.}
    \label{fig:logistic_details}
\end{figure}

Figure~\ref{fig:logistic_details} demonstrates the effect of IS and numerical preintegration on the proposed MLMC estimator for Example~\ref{ex:logistic}. Figure~\ref{fig:logistic_s1_dist} demonstrates that the approximate IS described in Proposition~\ref{prop:optimal_is} pushes SDE trajectories towards the rare-event set $\{X(T) > K\}$ for $K=1.3$. Figure~\ref{fig:logistic_s4_root} shows existence of unique root for~\eqref{eqn:root_finding} for a given realisation of $\mathbf{Z}_{-1}$.

\begin{figure}[h!]
    \centering
    \begin{subfigure}[b]{0.45\textwidth}
        \centering
        \includegraphics[width=\textwidth]{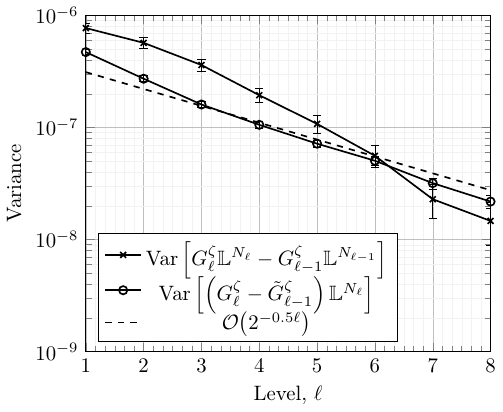}
        \caption{Example~\ref{ex:logistic}.}
        \label{fig:logistic_s2}
    \end{subfigure}
    \hfill
    \begin{subfigure}[b]{0.45\textwidth}
        \centering
        \includegraphics[width=\textwidth]{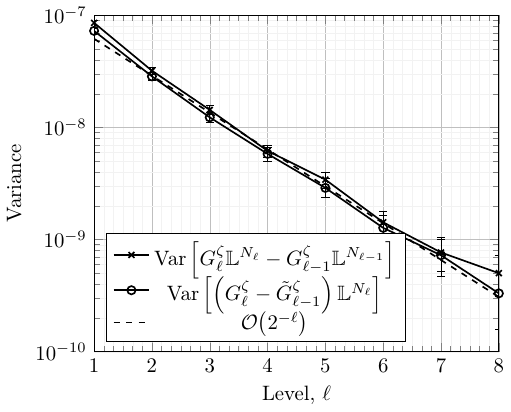}
        \caption{Example~\ref{ex:langevin}.}
        \label{fig:langevin_s2}
    \end{subfigure}
    \caption{Variance of MLMC level differences without Brownian-bridge preintegration with separate and common-likelihood IS coupling versus discretisation level $\ell$.}
    \label{fig:is_coupling_var}
\end{figure}

Figure~\ref{fig:is_coupling_var} compares variances of MLMC level-differences with IS using the separate- and common-likelihood approaches without Brownian-bridge preintegration. The variance decay rates without preintegration do not show any significant difference between the two IS coupling schemes for Examples~\ref{ex:logistic} and~\ref{ex:langevin}.

\begin{figure}[h!]
    \centering
    \begin{subfigure}[b]{0.45\textwidth}
        \centering
        \includegraphics[width=\textwidth]{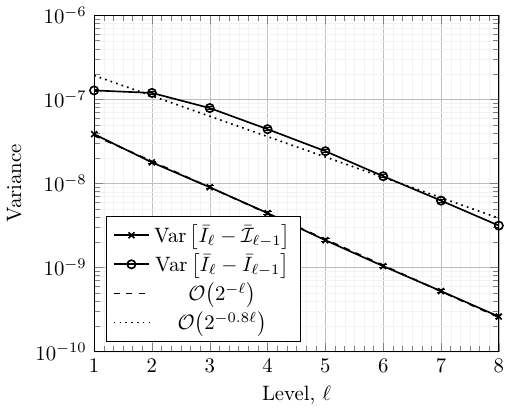}
        \caption{Example~\ref{ex:logistic}.}
        \label{fig:logistic_add1}
    \end{subfigure}
    \hfill
    \begin{subfigure}[b]{0.45\textwidth}
        \centering
        \includegraphics[width=\textwidth]{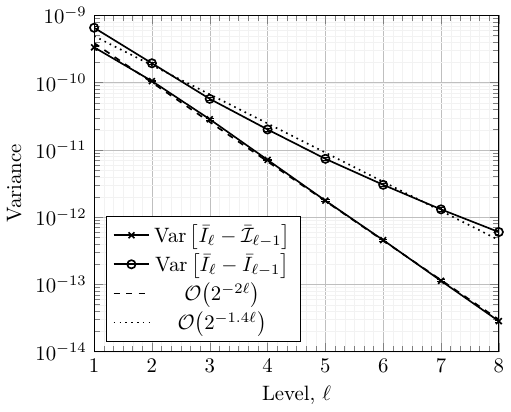}
        \caption{Example~\ref{ex:langevin}.}
        \label{fig:langevin_add1}
    \end{subfigure}
    \caption{Variance of MLMC level differences with Brownian-bridge preintegration with separate and common-likelihood IS coupling versus discretisation level $\ell$.}
    \label{fig:isns_coupling_var}
\end{figure}

Figure~\ref{fig:isns_coupling_var} compares variances of MLMC level-differences with IS using the separate- and common-likelihood approaches with Brownian-bridge preintegration. The variance decay rates with preintegration are lower than the expected decay rates for Lipschitz-continuous observables. This highlights the significance of combining preintegration with the common-likelihood IS coupling. This precise combination leads to MLMC complexity rates characteristic of Lipschitz-continuous observables.

The following consistency check was performed on Examples~\ref{ex:logistic} and~\ref{ex:langevin} to ensure that the preintegration error $\abs{\E{\mathcal{A}_\mathrm{MLMCISNS}} - \E{\bar{I}_L(\mathbf{Z}_{-1})}}$ is negligible in the considered $\tol_\mathrm{r}$ range. Let $\mathcal{A}_{1,\ell}$, $\mathcal{A}_{2,\ell}$, and $\mathcal{A}_{3,\ell}$ be MC estimators of $\E{\bar{I}_{\ell-1}(\mathbf{Z}_{-1})}$, $\E{\bar{I}_{\ell}(\mathbf{Z}_{-1})}$, and $\E{\bar{I}_{\ell} - \bar{\mathcal{I}}_{\ell-1}(\mathbf{Z}_{-1})}$ respectively. Then, it should be true that $\mathcal{A}_{1,\ell} - \mathcal{A}_{2,\ell} + \mathcal{A}_{3,\ell} \approx 0$. The consistency check verifies that this is true, to within the accuracy of MC statistical error. This is particularly important because $\bar{I}_{\ell-1}(\mathbf{Z}_{-1}) \neq \bar{\mathcal{I}}_{\ell-1}(\mathbf{Z}_{-1})$. Since $\Var{\mathcal{A}_{1,\ell} - \mathcal{A}_{2,\ell} + \mathcal{A}_{3,\ell}} \leq \Var{\mathcal{A}_{1,\ell}} + \Var{\mathcal{A}_{2,\ell}} + \Var{\mathcal{A}_{3,\ell}}$, the check computes the ratio
\begin{equation}
\label{eqn:mlmc_consistency_ratio}
\frac{\abs{\mathcal{A}_{1,\ell} - \mathcal{A}_{2,\ell} + \mathcal{A}_{3,\ell}}}{3 \left( \sqrt{\Var{\mathcal{A}_{1,\ell}}} + \sqrt{\Var{\mathcal{A}_{2,\ell}}} + \sqrt{\Var{\mathcal{A}_{3,\ell}}} \right)},
\end{equation}
where $\Var{\mathcal{A}_{1,\ell}}, \Var{\mathcal{A}_{2,\ell}}, \Var{\mathcal{A}_{3,\ell}}$ are empirical estimates for the variances of $\mathcal{A}_{1,\ell}$, $\mathcal{A}_{2,\ell}$, and $\mathcal{A}_{3,\ell}$. CLT implies that the probability of this ratio being greater than $1$ is close to $0.27\%$. Hence, if the ratio is greater than $1$, it indicates that the preintegration error is significant relative to the prescribed $\tol_\mathrm{r}$, and the parameters $\tol_\mathrm{RF}$ and $M_\text{Lag}$ should be changed. Tables~\ref{tab:logistic_mlmcisns_consistency} and~\ref{tab:langevin_mlmcisns_consistency} indicates that the ratio~\eqref{eqn:mlmc_consistency_ratio} is below $1$ with high probability for various $\ell$ and $M_\text{Lag}$ values, indicating negligible preintegration error for Examples~\ref{ex:logistic} and~\ref{ex:langevin} respectively.

\begin{table}
	\caption{Example~\ref{ex:logistic}. One realisation of ratio~\eqref{eqn:mlmc_consistency_ratio} at various discretisation levels $\ell$ and $M_\text{Lag}$ values for fixed $\tol_\mathrm{RF}=10^{-10}$.}
	\label{tab:logistic_mlmcisns_consistency}
	\begin{tabular}{||c||c|c|c|c||}
	\hline 
	$M_\text{Lag}$ & $2$ & $4$ & $8$ & $16$ \\ 
	\hline 
	$\ell$ &  &  &  &  \\ 
	\hline 
	1 & 0.06 & 0.14 & \red{1.05} & 0.31 \\ 
	\hline 
	2 & 0.09 & 0.03 & 0.10 & 0.23 \\ 
	\hline 
	3 & 0.12 & 0.31 & 0.43 & 0.72 \\ 
	\hline 
	4 & 0.04 & 0.02 & 0.02 & 0.04 \\ 
	\hline 
	5 & 0.16 & 0.36 & 0.13 & 0.19 \\ 
	\hline 
	6 & 0.13 & 0.02 & 0.08 & 0.14 \\ 
	\hline 
	7 & 0.14 & 0.18 & 0.05 & 0.01 \\ 
	\hline 
	8 & 0.00 & 0.11 & 0.08 & 0.20 \\ 
	\hline 
	\end{tabular} 
\end{table}

\begin{table}
	\caption{Example~\ref{ex:langevin}. One realisation of ratio~\eqref{eqn:mlmc_consistency_ratio} at various discretisation levels $\ell$ and $M_\text{Lag}$ values for fixed $\tol_\mathrm{RF}=10^{-10}$.}
	\label{tab:langevin_mlmcisns_consistency}
	\begin{tabular}{||c||c|c|c|c||}
	\hline 
	$M_\text{Lag}$ & $2$ & $4$ & $8$ & $16$ \\ 
	\hline 
	$\ell$ &  &  &  &  \\ 
	\hline 
	1 & 0.48 & 0.39 & 0.21 & 0.14 \\ 
	\hline 
	2 & 0.07 & 0.25 & 0.42 & 0.12 \\ 
	\hline 
	3 & 0.36 & 0.18 & 0.19 & 0.16 \\ 
	\hline 
	4 & 0.43 & 0.07 & 0.09 & 0.28 \\ 
	\hline 
	5 & 0.15 & 0.26 & 0.06 & 0.04 \\ 
	\hline 
	6 & 0.09 & 0.59 & 0.04 & 0.06 \\ 
	\hline 
	7 & 0.36 & 0.27 & 0.16 & 0.09 \\ 
	\hline 
	8 & 0.17 & 0.02 & 0.29 & 0.01 \\ 
	\hline 
	\end{tabular} 
\end{table}

\section{Ornstein--Uhlenbeck example}
\label{app:A3}

\begin{figure}[h!]
    \centering
    \begin{subfigure}[b]{0.45\textwidth}
        \centering
        \includegraphics[width=\textwidth]{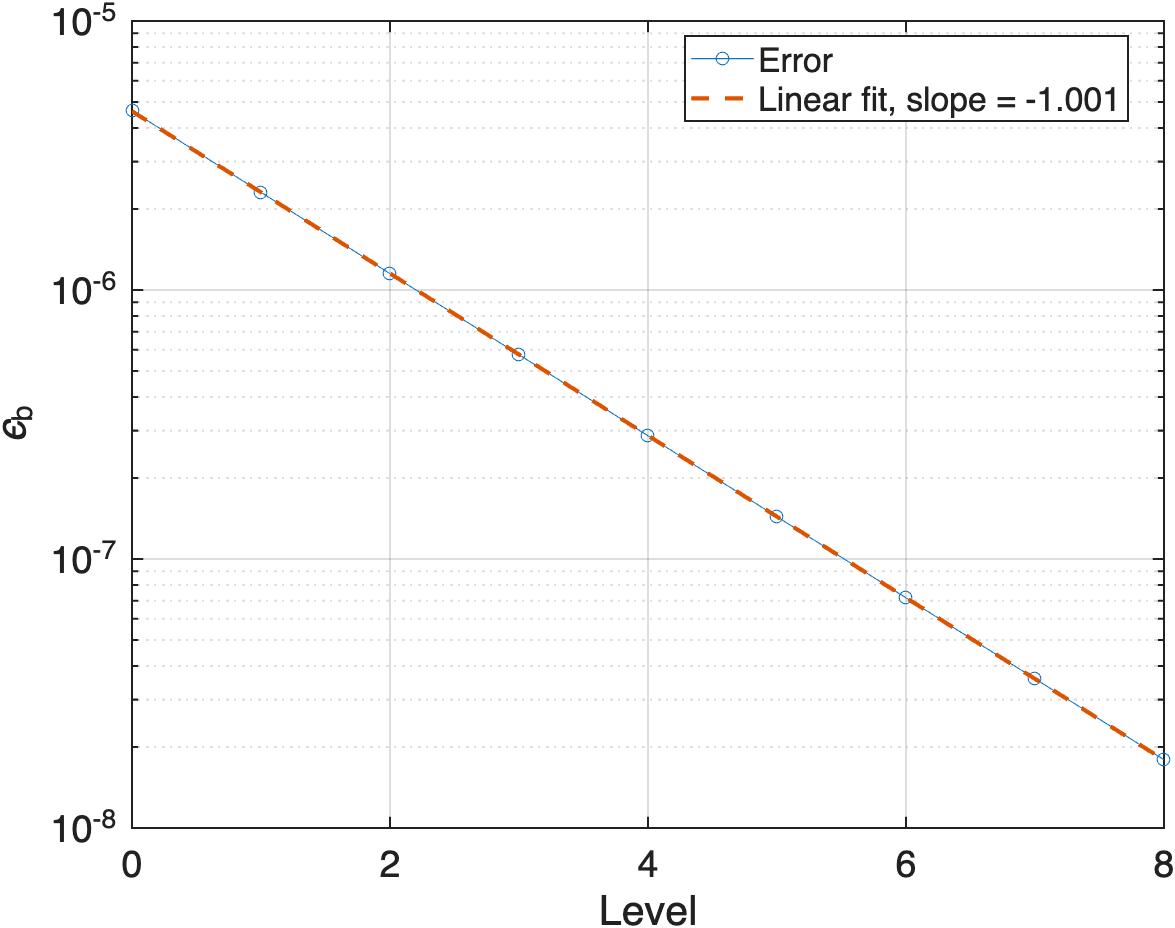}
        \caption{Euler--Maruyama error versus discretisation level $\ell$}
        \label{fig:gaussian_euler_bias}
    \end{subfigure}
    \hfill
    \begin{subfigure}[b]{0.45\textwidth}
        \centering
        \includegraphics[width=\textwidth]{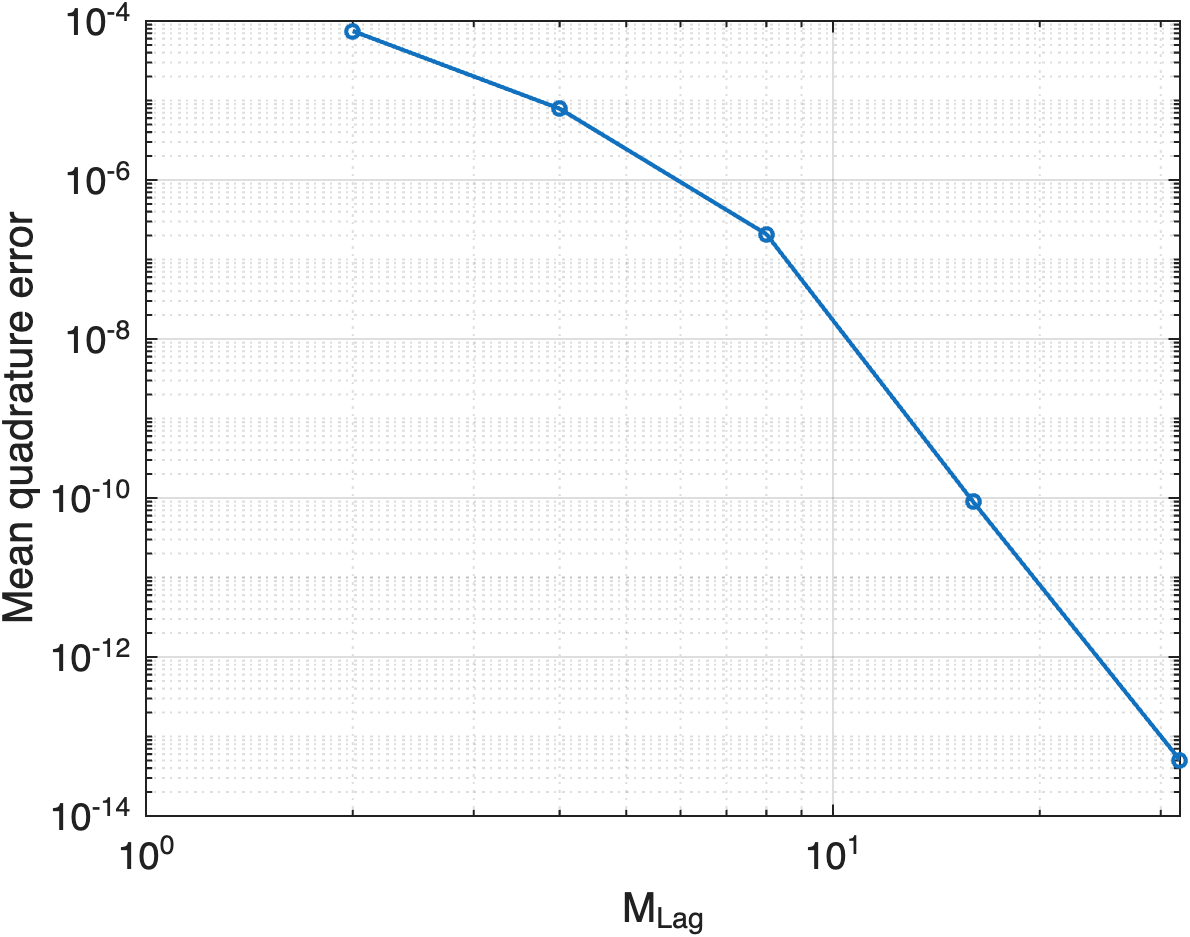}
        \caption{Gauss--Laguerre quadrature error}
        \label{fig:gaussian_quadrature_error}
    \end{subfigure}
    \caption{Error analysis of MLMC estimator of $\prob{X(T) > K}$ with IS and Brownian-bridge preintegration for Example~\ref{ex:ornstein}.}
    \label{fig:gaussian_error}
\end{figure}

\begin{example}{(One-dimensional Ornstein--Uhlenbeck dynamics)}
	\label{ex:ornstein}
	Let $X:[0,T] \times \Omega \rightarrow \mathbb{R}$ denote the state of the Ornstein--Uhlenbeck process following the It\^o SDE:
	\begin{empheq}[left=\empheqlbrace, right = \cdot]{equation} 
			\label{eqn:ou_sde}
			\begin{alignedat}{2}
					\dd X(t) &= -a X(t) \dd t + \sigma \dd W(t), \quad t>0 \\
					X(0) &= x_0, 
			\end{alignedat}
	\end{empheq}
	$W:[0,T] \times \Omega \rightarrow \mathbb{R}$ is a standard one-dimensional Wiener process. $a>0$, $\sigma>0$ are constant parameters. The quantity of interest is $\prob{X(T) > K}$. The parameters are set to $T = 1$, $a = 0.1$, $\sigma = 0.2$, $x_0 = 5$ and $K = 5.2$, which corresponds to $\prob{X(T) > K} = 1.93 \times 10^{-4}$.
\end{example}
Example~\ref{ex:ornstein} has globally Lipschitz continuous drift and uniform ellipticity, satisfying the standing assumptions of this work. For $1-a \Delta t > 0$, it is easy to show that its Euler--Maruyama time discretisation with $N$ uniform time steps satisfies:
\begin{align*}
	X(T) &\sim \mathcal{N} \left( x_0e^{-aT}, \frac{\sigma^2}{2a} (1-e^{-2aT}) \right), \\
	\bar{X}_N(T) &\sim \mathcal{N} \left( x_0(1-a \Delta t)^N, \sigma^2 \Delta t \sum_{j=0}^{N-1} (1-a \Delta t)^{2j} \right), \quad \Delta t = \frac{T}{N} \cdot
\end{align*}
Hence,
\begin{align*}
	\prob{X(T) > K} &= \Phi \left( \frac{x_0e^{-aT} - K}{\sqrt{\frac{\sigma^2}{2a} (1-e^{-2aT})}} \right), \\
	\prob{\bar{X}_N(T) > K} &= \Phi \left( \frac{ x_0(1-a \Delta t)^N - K}{\sqrt{\sigma^2 \Delta t \sum_{j=0}^{N-1} (1-a \Delta t)^{2j}}} \right),
\end{align*}
where $\Phi$ is the standard normal cumulative distribution function. Figure~\ref{fig:gaussian_euler_bias} plots the discretisation error $\abs{\prob{X(T) > K} - \prob{\bar{X}_{N_\ell}(T) > K}}$ versus discretisation level $\ell$, verifying $\order{N^{-1}}$ weak convergence.

\begin{figure}[h!]
	\centering
	\includegraphics[width=0.9\textwidth]{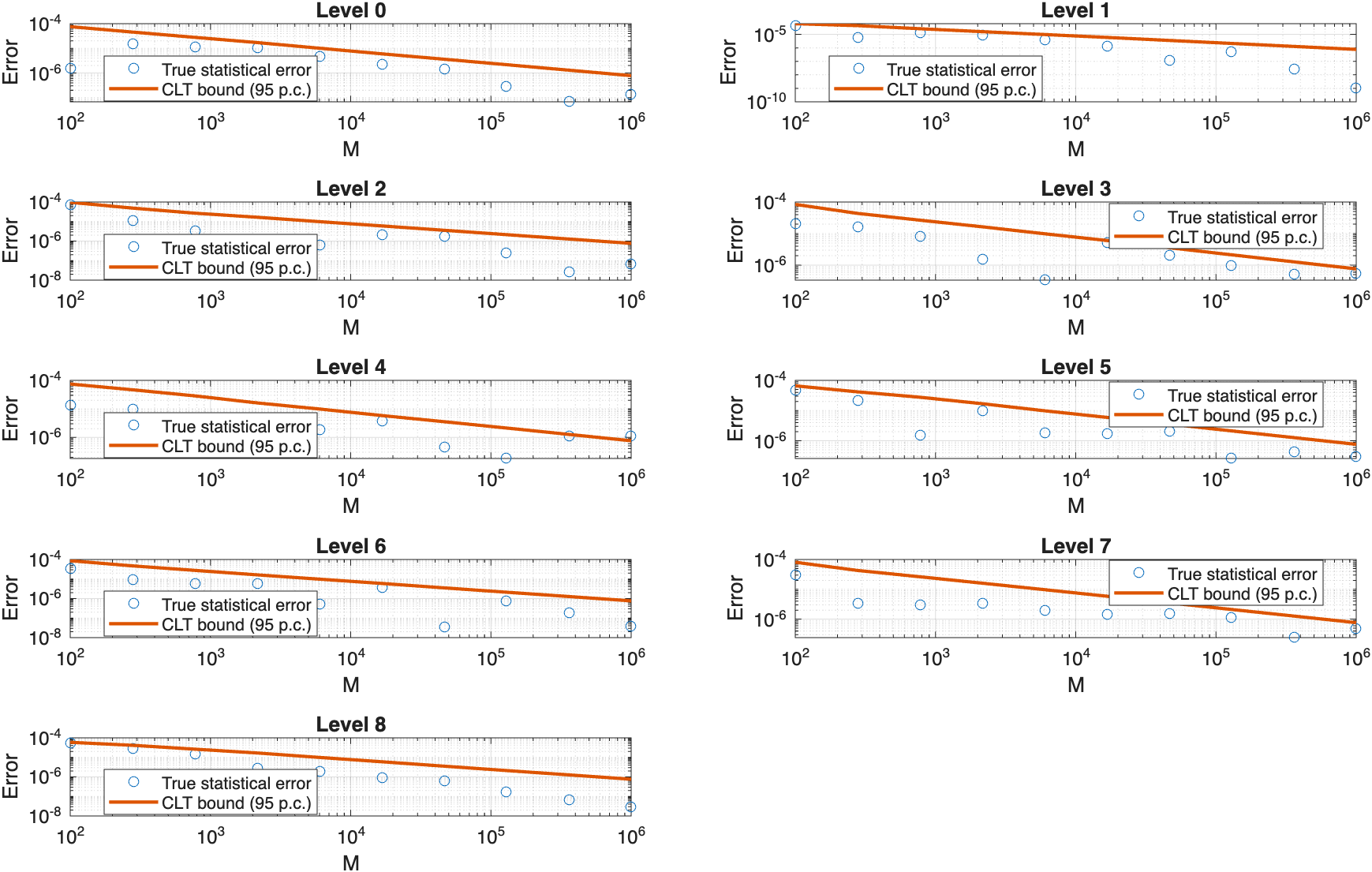}
	\caption{Statistical error analysis of the IS estimators of $\prob{\bar{X}_{N_\ell}(T) > K}$ for Example~\ref{ex:ornstein}. Each panel plots one realisation of the exact statistical error and the corresponding CLT bound ($95\%$ CI) for each discretisation level $\ell$.}
	\label{fig:gaussian_is}
\end{figure}

Next, consider a constant IS function $\zeta \in \mathbb{R}$. The solution of~\eqref{eqn:controlled_sde} for the Ornstein--Uhlenbeck process and this IS function is:
\begin{align*}
	X^\zeta(T) &\sim \mathcal{N} \left( \frac{\zeta \sigma}{a} (1-e^{-aT}) + x_0 e^{-aT}, \frac{\sigma^2}{2a}(1-e^{-2aT}) \right), \\
	\mathbb{L}_T &= \exp \left\{ - \zeta W(T) - \frac{\zeta^2 T}{2} \right\} \cdot
\end{align*}
A suitable choice of $\zeta$ for the rare-event $\{X(T)>K\}$ is such that $\E{X^\zeta(T)} = K$. This implies:
\begin{equation*}
	\zeta_K = \frac{a}{\sigma} \left( \frac{K - x_0 e^{-aT}}{1-e^{-aT}} \right) \cdot
\end{equation*}
One can verify that $\E{\mathbbm{1}_{\{X^\zeta(T) > K\}} \mathbb{L}_T} = \prob{X(T) > K} = \Phi \left( \frac{x_0e^{-aT} - K}{\sqrt{\frac{\sigma^2}{2a} (1-e^{-2aT})}} \right)$:
\begin{align*}
	&\E{\mathbbm{1}_{\{X^\zeta(T) > K\}} \mathbb{L}_T} = \int_K^\infty \E{\mathbb{L}_T \mid X^\zeta(T) = x} \rho (x) \dd x \\
	&= \int_K^\infty \exp \left\{ -\zeta \E{W(T) \mid X^\zeta(T) = x} + \frac{\zeta^2}{2} \Var{W(T) \mid X^\zeta(T)=x} - \frac{\zeta^2 T}{2} \right\} \rho(x) \dd x,
\end{align*}
where $\rho$ is the probability density function of $X^\zeta(T)$. Observing that $\left( X^\zeta(T), W(T) \right)$ is jointly Gaussian, we know that the conditional distribution of  $W(T)$ given $X^\zeta(T)$ is also Gaussian with:
\begin{align*}
	\text{Cov}[X^\zeta(T), W(T)] &= \frac{\sigma}{a} \left(1 - e^{-aT} \right), \\
	\E{W(T) \mid X^\zeta(T) = x} &= \frac{2(1-e^{-aT})}{\sigma(1-e^{-2aT})} \left( x - x_0e^{-aT} - \frac{\zeta \sigma}{a} (1 - e^{-aT}) \right), \\
	\Var{W(T) \mid X^\zeta(T)=x} &= T - \frac{2(1 - e^{-aT})}{a(1 + e^{-aT})} \cdot 
\end{align*}
Using the above and simplifying, one gets:
\begin{equation*}
	\E{\mathbbm{1}_{\{X^\zeta(T) > K\}} \mathbb{L}_T} = \Phi \left( \frac{x_0e^{-aT} - K}{\sqrt{\frac{\sigma^2}{2a} (1-e^{-2aT})}} \right) \cdot
\end{equation*}
This verifies that the IS estimator is unbiased. Figure~\ref{fig:gaussian_is} further verifies the convergence of the discrete IS estimator of $\E{\mathbbm{1}_{\{\bar{X}^\zeta_{N_\ell}(T) > K\}} \mathbb{L}^{N_\ell}}$ to $\prob{\bar{X}_{N_\ell}(T) > K}$ by plotting $\abs{\prob{\bar{X}_{N_\ell}(T) > K} - \E{\mathbbm{1}_{\{\bar{X}^\zeta_{N_\ell}(T) > K\}} \mathbb{L}^{N_\ell}}}$ and its corresponding CLT bound (95\% CI) over increasing samples $M$ for each discretisation level $\ell$.  

Consider the Brownian-bridge construction introduced in Section~\ref{sec:ns}. Let $y$ indicate the first Brownian-bridge variable used to get the terminal Wiener process value. From~\eqref{eqn:terminal_bridge_value}, $W(T) = \sqrt{T} y$. For any $\mathbf{z}_{-1} \in \mathbb{R}^{N-1}$, one gets:
\begin{equation*}
	\mathbb{L}^N(y,\mathbf{z}_{-1}) = \exp \left\{ - \zeta \sqrt{T} y - \frac{\zeta^2 T}{2} \right\}
\end{equation*}
Next, the preintegral~\eqref{eqn:smoothed_integrand} for some root $y_N^* \in \mathbb{R}$ is:
\begin{equation*}
	I_N(\mathbf{z}_{-1}) = \frac{1}{\sqrt{2 \pi}} \int_{y_N^*(\mathbf{z}_{-1})}^\infty \exp \left\{ - \zeta \sqrt{T} y - \frac{\zeta^2 T}{2} \right\} \exp{-\frac{y^2}{2}} \dd y = \Phi \left( - y_N^*(\mathbf{z}_{-1}) - \zeta \sqrt{T}  \right) \cdot
\end{equation*}
Figure~\ref{fig:gaussian_quadrature_error} shows rapid convergence of its Gauss--Laguerre approximation~\eqref{eqn:laguerre} with respect to $M_\text{Lag}$. Figure~\ref{fig:gaussian_quadrature_error} plots $\abs{\E{\bar{I}_N(\mathbf{Z}_{-1}) - I_N(\mathbf{Z}_{-1})}}$ for $N=2^6$ versus different values of  $M_\text{Lag}$, estimated using a sample mean with $10^6$ realisations of $\mathbf{Z}_{-1}$. The quadrature error almost reaches machine-precision with $M_\text{Lag}=32$.

\begin{figure}[h!]
	\centering
	\includegraphics[width=0.9\textwidth]{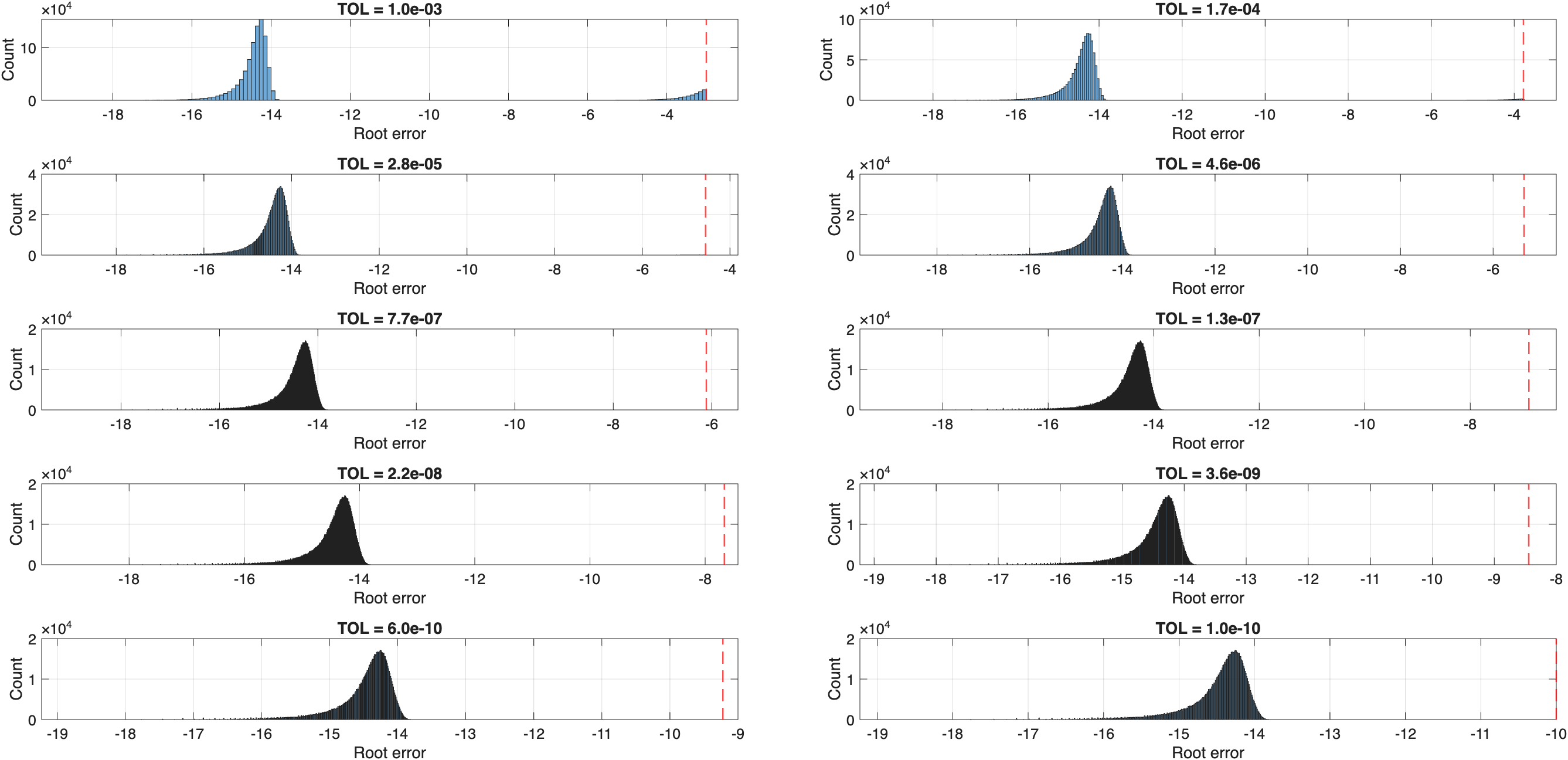}
	\caption{MATLAB numerical root-finding error analysis for Example~\ref{ex:ornstein}. Each panel represents the distribution of root-finding error for different input $\tol_\mathrm{RF}$.}
	\label{fig:gaussian_root_error}
\end{figure}

Next, to see how $I_N(\mathbf{z}_{-1})$ behaves with respect to $\mathbf{z}_{-1}$, consider a 2-step Euler--Maruyama discretisation of~\eqref{eqn:controlled_sde} corresponding to the SDE~\eqref{eqn:ou_sde} and constant IS function $\zeta$. It is easy to see that:
\begin{equation*}
	\bar{X}^\zeta_2(T)(y,z) =  \frac{\sigma \sqrt{T}}{2} \left( 2 - \frac{a T}{2} \right) y - \frac{\sigma a T \sqrt{T}}{4} z + x_0 \left( 1 - \frac{a T}{2} \right)^2 + \frac{\sigma \zeta T}{2} \left( 2 - \frac{aT}{2}\right)
\end{equation*}	
This implies that the linear mapping $y \mapsto \bar{X}^\zeta_2(T)(y,z)$ satisfies the monotonicity and growth conditions required to have a unique root $y_2^* \in \mathbb{R}$ of~\eqref{eqn:root_finding} for a given $z$. In this case, the root is given as:
\begin{equation*}
y_2^*(z) = \frac{K - x_0 \left( 1 - \frac{a T}{2} \right)^2 -  \frac{\sigma \zeta T}{2} \left( 2 - \frac{aT}{2}\right) + \frac{\sigma a T \sqrt{T}}{4} z}{\frac{\sigma \sqrt{T}}{2} \left( 2 - \frac{a T}{2} \right)} \cdot
\end{equation*}
$y_2^*(z)$ is a linear function of $z$ and $\Phi$ is a $C^\infty$-function in $\mathbb{R}$. Hence, $I_2(z)$ is a smooth function of $z$, much smoother than the original integrand $\mathbbm{1}_{\{\bar{X}_2(T) > K\}}$. One can similarly prove that $\bar{X}^\zeta_4(T)(y,z_1,z_2,z_3)$ is a linear function of $(y,z_1,z_2,z_3)$ for a 4-step Euler--Maruyama discretisation of~\eqref{eqn:controlled_sde} for Example~\ref{ex:ornstein} and constant $\zeta$. Hence, $y_4^*(z_1,z_2,z_3)$ can also be computed exactly. Figure~\ref{fig:gaussian_root_error} shows the distribution of the root-finding error $\abs{\bar{y}_4^*(Z_1,Z_2,Z_3) - y_4^*(Z_1,Z_2,Z_3)}$ for $10^6$ realisations of $(Z_1,Z_2,Z_3)$ for different input $\tol_\mathrm{RF}$ in the \texttt{fzero} routine in \texttt{MATLAB}. Figure~\ref{fig:gaussian_root_error} shows that~\eqref{eqn:root_finding} is solved up to $\tol_\mathrm{RF}$ for all realisations. 

\begin{figure}[h!]
	\centering
	\includegraphics[width=0.9\textwidth]{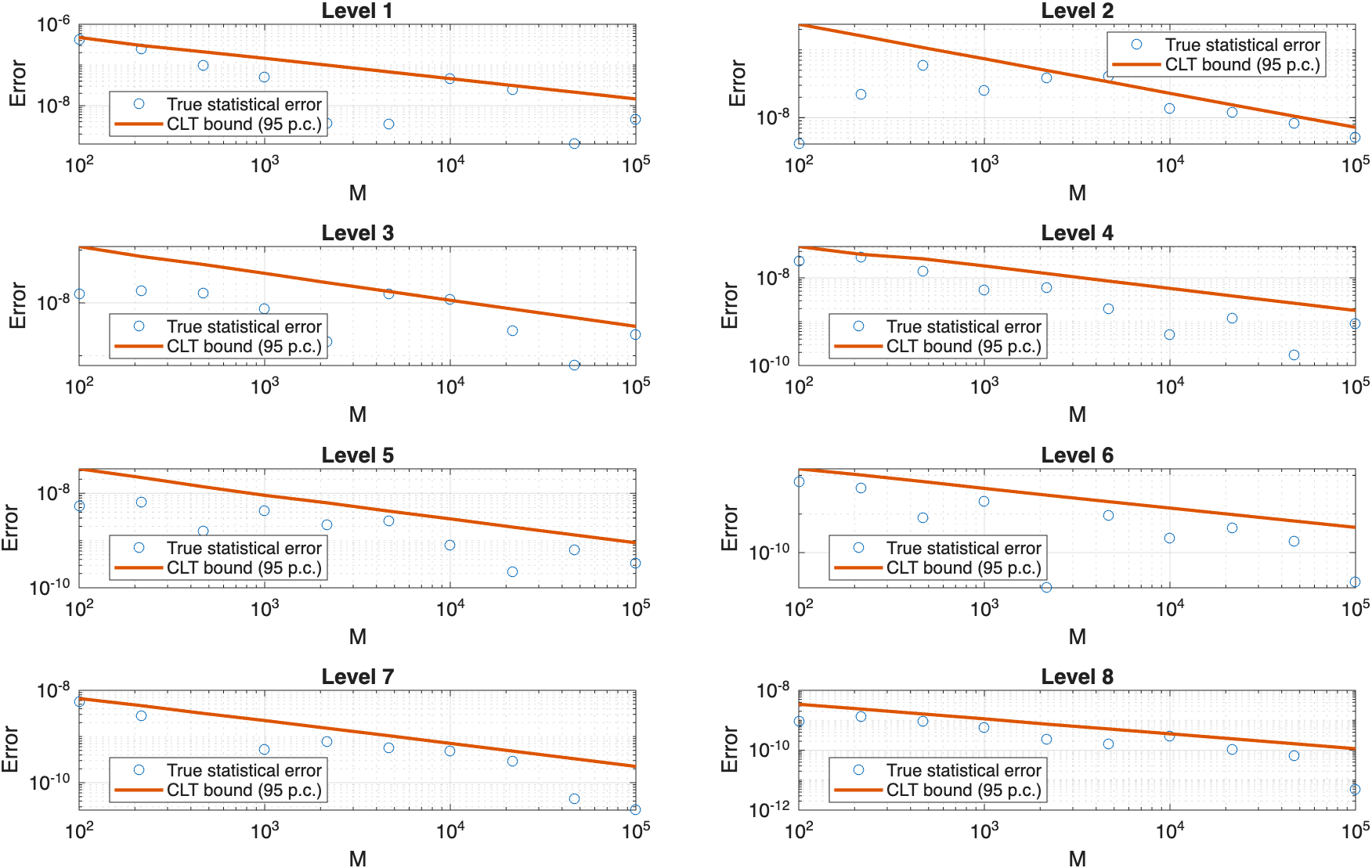}
	\caption{Statistical error analysis of the MC estimators of $\E{I_\ell(\mathbf{Z}_{-1}) - I_{\ell-1}(\mathbf{Z}_{-1})}$ for Example~\ref{ex:ornstein}. Each panel plots one realisation of the exact statistical error and the corresponding CLT bound ($95\%$ CI) for each discretisation level $\ell$.}
	\label{fig:gaussian_stat_error}
\end{figure}

Figure~\ref{fig:gaussian_stat_error} verifies convergence of the MC estimator of $\E{I_\ell(\mathbf{Z}_{-1}) - I_{\ell-1}(\mathbf{Z}_{-1})}$ to $\left( \prob{\bar{X}_{N_\ell}(T) > K} - \prob{\bar{X}_{N_{\ell-1}}(T) > K} \right)$ as the number of samples increases for different discretisation levels $\ell$. 

\begin{figure}[h!]
    \centering
    \begin{subfigure}[b]{0.45\textwidth}
        \centering
        \includegraphics[width=\textwidth]{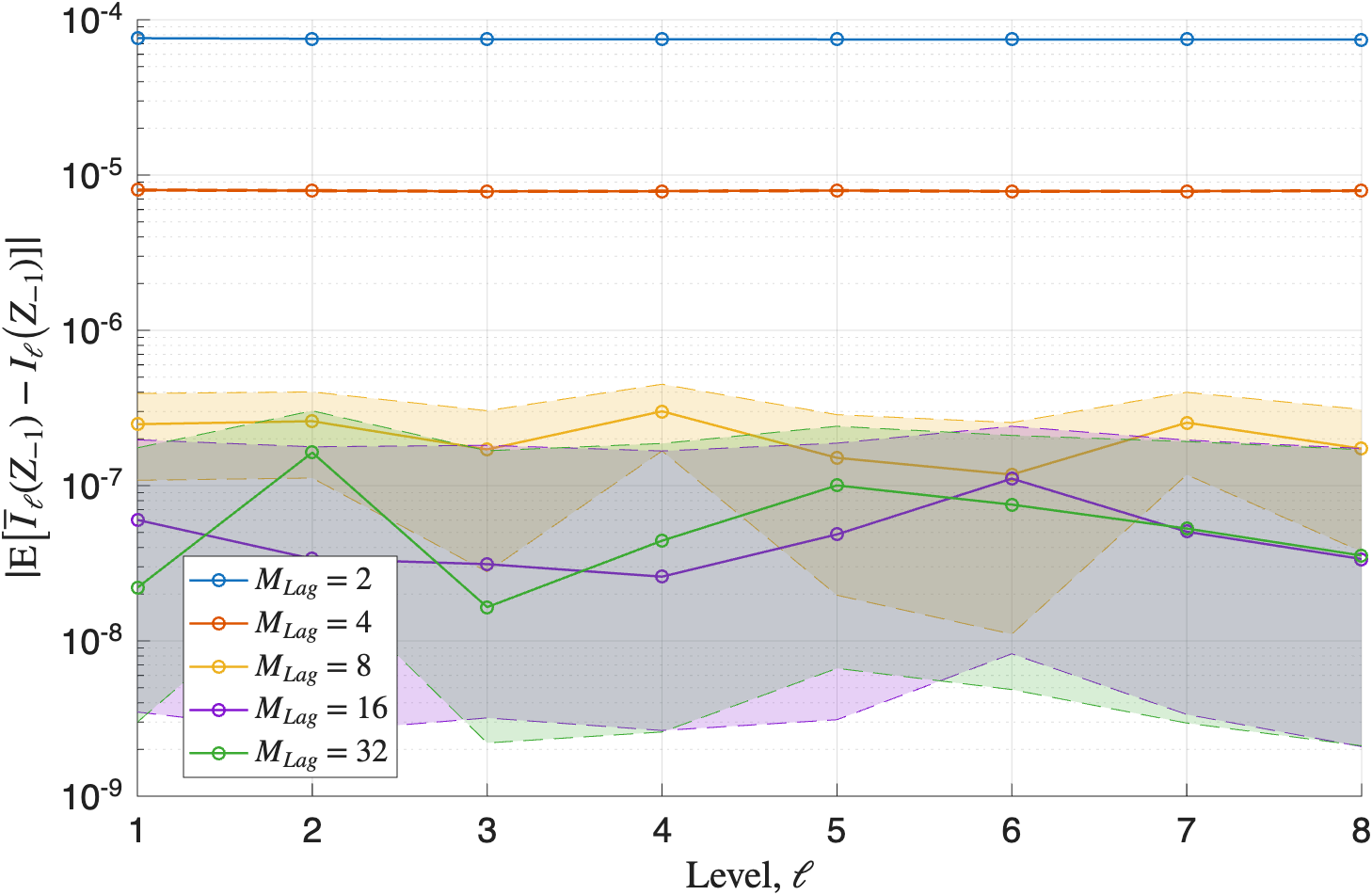}
        \caption{$\abs{\E{\bar{I}_\ell(\mathbf{Z}_{-1}) - I_\ell(\mathbf{Z}_{-1})}}$}
        \label{fig:gaussian_mc_telescope}
    \end{subfigure}
    \hfill
    \begin{subfigure}[b]{0.45\textwidth}
        \centering
        \includegraphics[width=\textwidth]{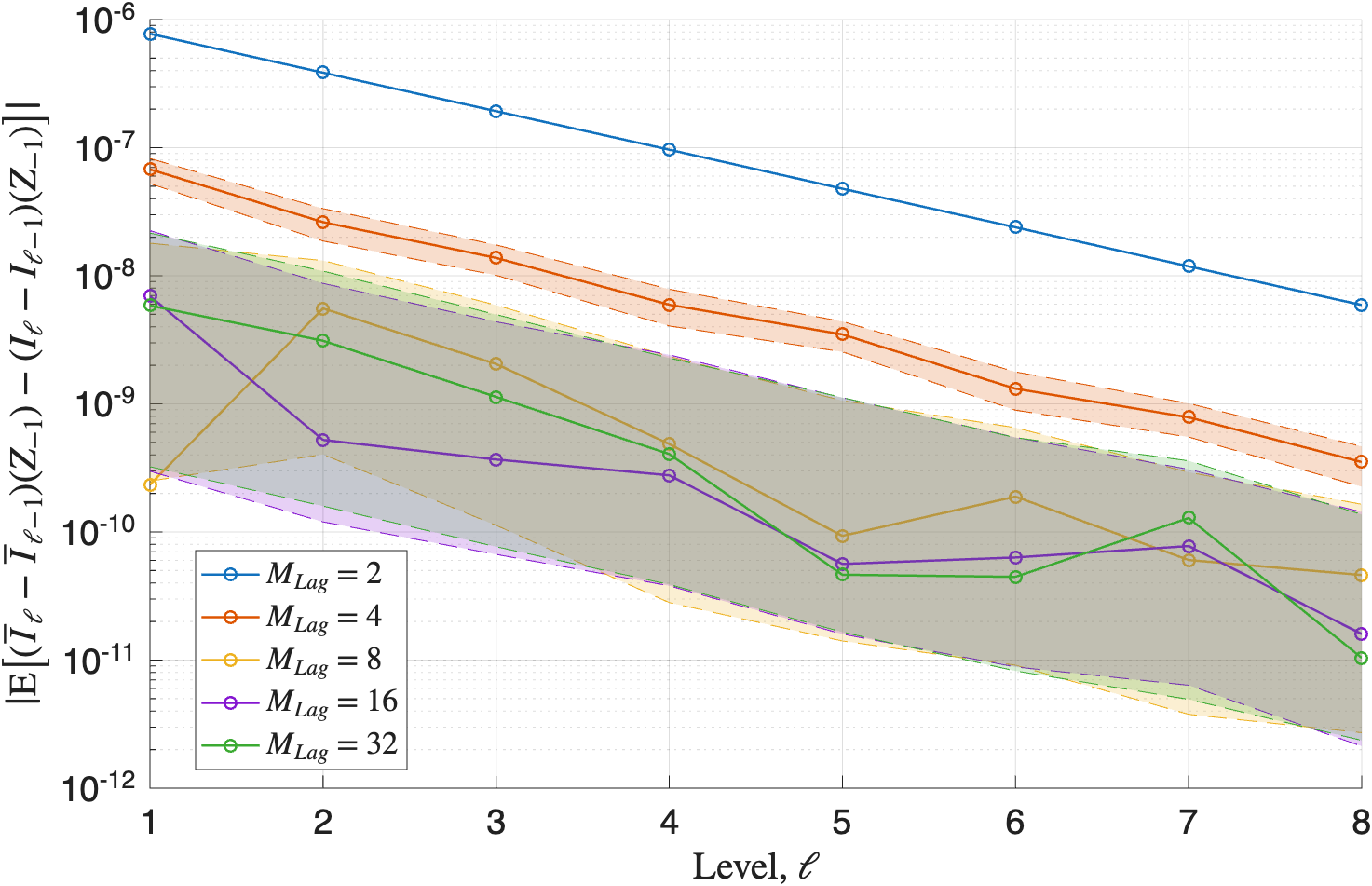}
        \caption{$\abs{\E{(\bar{I}_\ell-\bar{I}_{\ell-1})(\mathbf{Z}_{-1}) - (I_\ell-I_{\ell-1})(\mathbf{Z}_{-1})}}$}
        \label{fig:gaussian_mlmc_telescope}
    \end{subfigure}
    \caption{Root-finding and quadrature error analysis of the MC estimators of $\E{I_\ell(\mathbf{Z}_{-1})}$ and $\E{(\bar{I}_\ell-\bar{I}_{\ell-1}(\mathbf{Z}_{-1})}$ for Example~\ref{ex:ornstein}. MC estimates with $10^5$ samples and 95\% CI plotted versus discretisation level $\ell$ plotted for fixed $\tol_\mathrm{RF} = 10^{-10}$ and varying $M_\text{Lag}$.}
    \label{fig:gaussian_telescope}
\end{figure}

Figure~\ref{fig:gaussian_telescope} verifies the bias resulting from numerical preintegration in the MC estimator of $\E{\bar{I}_\ell(\mathbf{Z}_{-1})}$ and the level difference $\E{(\bar{I}_\ell-\bar{I}_{\ell-1}(\mathbf{Z}_{-1})}$. For a fixed $M_\text{Lag}$ and $\tol_\mathrm{RF}$, Figure~\ref{fig:gaussian_mc_telescope} shows that the bias of the single-level estimator  is constant throughout the levels, whereas Figure~\ref{fig:gaussian_mlmc_telescope} shows that the level difference estimator's numerical preintegration bias converges at the rate $\order{2^{-\ell}}$ for all levels in the tested $M_\text{Lag}$ range. For a fixed $\ell$ and $\tol_\mathrm{RF}$, both Figures~\ref{fig:gaussian_mc_telescope} and~\ref{fig:gaussian_mlmc_telescope} show that the bias decreases with $M_\text{Lag}$. The MC estimator's statistical error begins to dominate at high $M_\text{Lag}$ regimes.




\end{appendices}
%

\bibliography{sn-bibliography}

\end{document}